\documentclass[10pt]{article}

\usepackage{amsmath,amssymb,amsthm,mathtools}
\usepackage{bm}
\usepackage{enumitem}
\usepackage{hyperref}

\usepackage[paperwidth=210mm,paperheight=220mm,margin=0.75in]{geometry}
\usepackage{amsmath,graphicx,tikz}

\usepackage{standalone}
\usepackage{amsmath,graphicx,tikz}
\usetikzlibrary{arrows.meta,decorations.pathreplacing}

\usepackage{cite}
\usepackage{amssymb,amsfonts}
\usepackage{algorithmic}
\usepackage{graphicx}
\usepackage{textcomp}
\usepackage{xcolor}
\usepackage{algorithm}
\usepackage{xcolor,cancel}
\usepackage{dsfont}
\usepackage{amsmath,mathabx}
\usepackage{soul,xcolor}
\usepackage{stmaryrd}
\usepackage{balance}
\usepackage{url}
 \usepackage{booktabs} 
 \usepackage{wrapfig}
 \usepackage{flafter}

\newcommand{\fix}{\operatorname{fix}}

\newcommand{\Var}{\text{Var}}

\usepackage{cleveref}

\Crefname{corollary}{Corollary}{Corollaries}
\Crefname{eqnarray}{eq.}{eqs.}
\Crefname{equation}{eq.}{eqs.}

\Crefname{figure}{Fig.}{Figs.}
\Crefname{tabular}{Tab.}{Tabs.}
\Crefname{table}{Tab.}{Tabs.}
\Crefname{proposition}{Prop.}{Propositions}
\Crefname{theorem}{Thm.}{Thms.}
\Crefname{definition}{Def.}{Defs.} 
\Crefname{section}{Section}{Sections}
\Crefname{lemma}{Lemma}{Lemmas}
\Crefname{assumption}{Assumption}{Assumptions}

\def\barf{{\widebar{f}}}

\newtheorem{theorem}{Theorem}[section]
\newtheorem{lemma}[theorem]{Lemma}

\newtheorem{corollary}[theorem]{Corollary}

\allowdisplaybreaks[4] 

\newcommand{\real}{\mathbb{R}}

\newcommand{\e}{\operatorname{e}}
  
\newcommand{\cD}{{\cal D}}

\newcommand{\cP}{{\cal P}}

\newcommand{\cA}{{\cal A}}

\newcommand{\cE}{{\cal E}}

\newcommand{\cF}{{\cal F}}

\newcommand{\cU}{{\cal U}}

\newcommand{\cH}{{\cal H}}
\newcommand{\cV}{{\cal V}}
\newcommand{\cX}{{\cal X}}

\newcommand{\osLip}{\mathsf{osLip}}
\newcommand{\Lip}{\mathsf{Lip}}

\newcommand{\sfG}{\mathsf{G}}
\newcommand{\sfF}{\mathsf{F}}

\DeclareMathOperator*{\argmin}{arg\,min}

\makeatletter
\newcommand\gobblepars{%
	\@ifnextchar\par%
	{\expandafter\gobblepars\@gobble}%
	{}}
\makeatother

\def\wham#1{\smallbreak\pagebreak[3]%
	\noindent\textbf{#1}\ \ \gobblepars}
	
\def\whamrm#1{\smallbreak\pagebreak[3]%
	\noindent{{\upshape\rm#1}}\ \ \gobblepars}

\def\xRM{x^{  \text {\tiny \sf RM}}}

\def\xRS{x^{  \text {\tiny \sf RS}}}

\def\dotxRM{\dot{x}^{  \text {\tiny \sf RM}}}

\def\xPsi{x^{  \text {\tiny \sf F}}}

\def\psiF{\psi^{  \text {\tiny \sf F}}}

\def\eqdef{\mathbin{:=}}

\def\barF{\overline{\textsf{F}}}

\def\barphi{\widebar{\phi}}

\def\Expect{{\sf E}}

\def\transpose{{\intercal}}

\makeatletter
\@ifundefined{blue}{}{}
\makeatother

\def\wham#1{\smallbreak\pagebreak[3]%
	\noindent\textbf{#1}\ \ \gobblepars}
	
\def\whamrm#1{\smallbreak\pagebreak[3]%
	\noindent{{\upshape\rm#1}}\ \ \gobblepars}

 \def\whamb{\wham{$\bullet$}}

\newenvironment{runningexample}[1]
{
    \par\medskip
    \noindent\rule{\linewidth}{0.4pt}
    \par\smallskip
    \noindent\textbf{Running Example -- #1}
    \par\smallskip
    \noindent\ignorespaces
}
{
    \par\smallskip
    \noindent\rule{\linewidth}{0.4pt}
    \par\medskip
}

\def\tilxRM{\tilde{x}^{  \text {\tiny \sf RM}}}

\def\dottilxRM{\dot{\tilde{x}}^{  \text {\tiny \sf RM}}}

\def\xRMocp{x^{  \text {\tiny \sf RM}*}}

\title{Stochastic Sampled-Data Systems With Decision-Dependent Distributions: 
Online and Simulation-Based Implementation}
\author{Caio Kalil Lauand\thanks{C. Kalil Lauand is with the Division of Systems Engineering,
Boston University, Boston, MA 02215 USA (email: \texttt{cklauand@bu.edu}).} \qquad  Francesco Bullo\thanks{F. Bullo is with the Center for Control, Dynamical Systems, and Computation, UC Santa Barbara, Santa Barbara, CA 93106 USA (email: \texttt{bullo@ucsb.edu}).} \qquad Emiliano Dall'Anese\thanks{E. Dall'Anese is with the Department of Electrical
and Computer Engineering and the Division of Systems Engineering, Boston University, Boston, MA 02215 USA (email: \texttt{edallane@bu.edu}). \\
The work of C. Kalil Lauand and E. Dall'Anese was supported in part by the National Science Foundation Award 2546893 and Award 2504084. \\
The authors thank Yiting Chen (Boston University) for the insightful discussions. 
}
}
\date{}

\begin{document}

\maketitle

\begin{abstract}
\noindent This paper considers a continuous-time--discrete-time (CT--DT) feedback architecture in which a continuous-time plant is controlled by a discrete-time optimization algorithm through sampling and zero-order hold mechanisms. The  algorithm is designed to solve a stochastic optimization problem with decision-dependent distributions. At the beginning of the $k^{\text{th}}$ sampling interval $[kT,(k+1)T)$ of length $T>0$, the discrete-time subsystem observes the sampled state $x_k=x(kT)$ of the continuous-time system and outputs a decision $u_k$ by performing $n\geq 1$ algorithmic iterations. The distinctive feature is the decision-dependent distribution in the stochastic  problem: the decision $u_k$ is sent to a population, which in turn responds with a random vector $v_k$ whose distribution depends on $u_k$. The realized population response $v_k$ then serves as the input driving the plant throughout the sampling interval. For this closed-loop system, we establish stability in the sense of ultimate boundedness in first moment for general norms and in second moment when the plant-state norm is induced by an inner product, for both the plant's state and the controller's tracking error. As a consequence, we obtain asymptotic bounds on the expected deviation between the plant's state trajectory and that of an idealized averaged system, referred to as the reduced model (RM). The RM is motivated by the limiting regime in which 
$T\to0^+$ and  the stochastic problem is solved at any time, mirroring classical notions in singular perturbation theory. The theoretical results are illustrated through numerical experiments.
\end{abstract}

% \clearpage
% \tableofcontents

% \clearpage

\section{Introduction}

\begin{figure}[t!]
\centering
\resizebox{.95\linewidth}{!}{% CT--DT stochastic interconnection (left) and its reduced model (right).
% Uses the paper's macros: \cD, \sfG, \Expect, \barf, \xRM, \dotxRM.
% Requires TikZ libraries arrows.meta and calc.
\usetikzlibrary{arrows.meta,calc}%
\begin{tikzpicture}[
  >={Stealth[length=2.2mm]},
  blk/.style={draw, thick, minimum height=12mm, inner sep=6pt, fill=white},
  hw/.style={blk, rounded corners=4pt, fill=gray!10, minimum width=17mm},
  oracle/.style={draw, dashed, rounded corners=3pt, inner sep=5pt, font=\small, align=center},
  lab/.style={font=\small, inner sep=2pt},
  line/.style={->, thick},
]

%======================== LEFT: CT--DT stochastic interconnection ========================
\node[blk]   (pop)   at (0,0)      {$v_k \sim \cD(u_k)$};
\node[hw]    (zoh)   at (4.3,0)    {};
\node[blk]   (plant) at (8.5,0)    {$\dot x(t) = f\big(x(t), v_k\big)$};
\node[blk, align=center] (alg) at (1.2,-3.4)
  {$u_{k-1,j+1} = \widehat{\sfG}\big(x_k,u_{k-1,j},w_{k-1,j}\big)$\\[3pt]
   $u_{k-1,0}=u_{k-1},\quad w_{k-1,0}=v_{k-1},\quad u_k = u_{k-1,n}$};
\node[hw]    (samp)  at (8.5,-3.4) {};

% ZOH symbol: axes with a single held pulse of width T
\node at ($(zoh.center)+(0,3.2mm)$) {ZOH};
\draw[thick] ($(zoh.center)+(-4.5mm,-3.6mm)$) -- ++(9mm,0);            % time axis
\draw[thick] ($(zoh.center)+(-2.5mm,-3.6mm)$) -- ++(0,4.4mm);          % vertical axis
\draw[gray, semithick] ($(zoh.center)+(-2.5mm,-0.8mm)$) -- ++(3.2mm,0) -- ++(0,-2.8mm); % held value
\node[font=\fontsize{4}{4}\selectfont, inner sep=0pt, anchor=north] at ($(zoh.center)+(0.7mm,-4.0mm)$) {$T$};

% sampler symbol: open switch with a closing arrow
\node[font=\large] at ($(samp.center)+(-2.3mm,1.3mm)$) {$T$};
\draw[thick] ($(samp.center)+(-5.2mm,-3.4mm)$) -- ++(4mm,0) -- ++(3.5mm,2.4mm);  % lead + blade
\draw[thick] ($(samp.center)+(2.4mm,-3.4mm)$) -- ++(3.8mm,0);                    % contact
\draw[semithick, -{Stealth[length=1.3mm]}] ($(samp.center)+(-0.3mm,-0.7mm)$)
  to[out=0, in=90] ($(samp.center)+(1.6mm,-3.1mm)$);                                 % closing arrow

% --- signal flow ---
\draw[line] (pop.center |- alg.north) -- node[lab, left] {$u_k$} (pop.south);
\draw[line] (pop.east) -- node[lab, above] {$v_k$} (zoh.west);
\draw[line] (zoh.east) -- node[lab, above] {$v_k$} (plant.west);
\draw[line] (plant.east) -- ++(7mm,0) coordinate (pe) |- (samp.east);
\node[lab, right] at ($(pe)!0.5!(pe |- samp.east)$) {$x(t)$};
\draw[line] (samp.west) -- node[lab, above] {$x_k = x(kT)$} (alg.east);

% stochastic oracle (only used when n > 1)
\node[oracle] (orc) at ($(alg.south)+(0,-17mm)$)
  {Simulator (only if $n>1$)\\[2pt]
   $w_{k-1,j} \sim \cD(u_{k-1,j}),\ \ j=1,\ldots,n-1$};
\draw[->, thick, dashed] ($(alg.south)+(-8mm,0)$) -- node[lab,left]  {$u_{k-1,j}$} ($(orc.north)+(-8mm,0)$);
\draw[->, thick, dashed] ($(orc.north)+(8mm,0)$)  -- node[lab,right] {$w_{k-1,j}$} ($(alg.south)+(8mm,0)$);

\node[font=\small, anchor=west] at ($(orc.east)+(10mm,0)$)
  {$v_k$ held on $t\in[kT,(k+1)T)$};

\node[font=\small\bfseries, anchor=south] at ($(pop.north)!0.5!(pe |- pop.north)+(0,4mm)$)
  {CT--DT Stochastic Interconnection};

%======================== divider ========================
\coordinate (xr) at ($(pe)+(11mm,0)$);
\draw[gray!60] ($(xr |- pop.north)+(0,9mm)$) -- ($(xr |- orc.south)$);

%======================== RIGHT: reduced model ========================
\node[blk, anchor=west] (rplant) at ($(xr)+(13mm,0)$)
  {$\dotxRM(t) = \barf\big(\xRM(t), u(t)\big)$};
\node[blk] (rfp) at (rplant.center |- alg) {$u(t) = u^\star\big(\xRM(t)\big)$};

\draw[line] (rplant.east) -- ++(7mm,0) coordinate (re) |- (rfp.east);
\node[lab, right] at ($(re)!0.5!(re |- rfp.east)$) {$\xRM(t)$};
\draw[line] (rfp.west) -- ++(-7mm,0) coordinate (rw) |- (rplant.west);
\node[lab, left] at ($(rw)!0.5!(rw |- rplant.west)$) {$u(t)$};

\node[font=\small, align=center] at (rfp.center |- orc)
  {$\barf(x,u) := \Expect_{v\sim\cD(u)}[f(x,v)]$\\[4pt]
   $u^\star(x) = \sfG(x,u^\star(x))$\\[4pt]
   $\sfG(x,u) := \Expect_{w\sim\cD(u)}[\widehat{\sfG}(x,u,w)]$};

\node[font=\small\bfseries, anchor=south] at ($(rplant.north)+(0,4mm)$)
  {Reduced Model ($u^\star(x) = \sfG(x,u^\star(x))$, $T\to0^+$)};

\end{tikzpicture}%
}
\caption{(Left) Description of the stochastic CT-DT interconnection; (Right) Representation of the reduced model.}
\label{fig:CTDT_diag}
\end{figure}
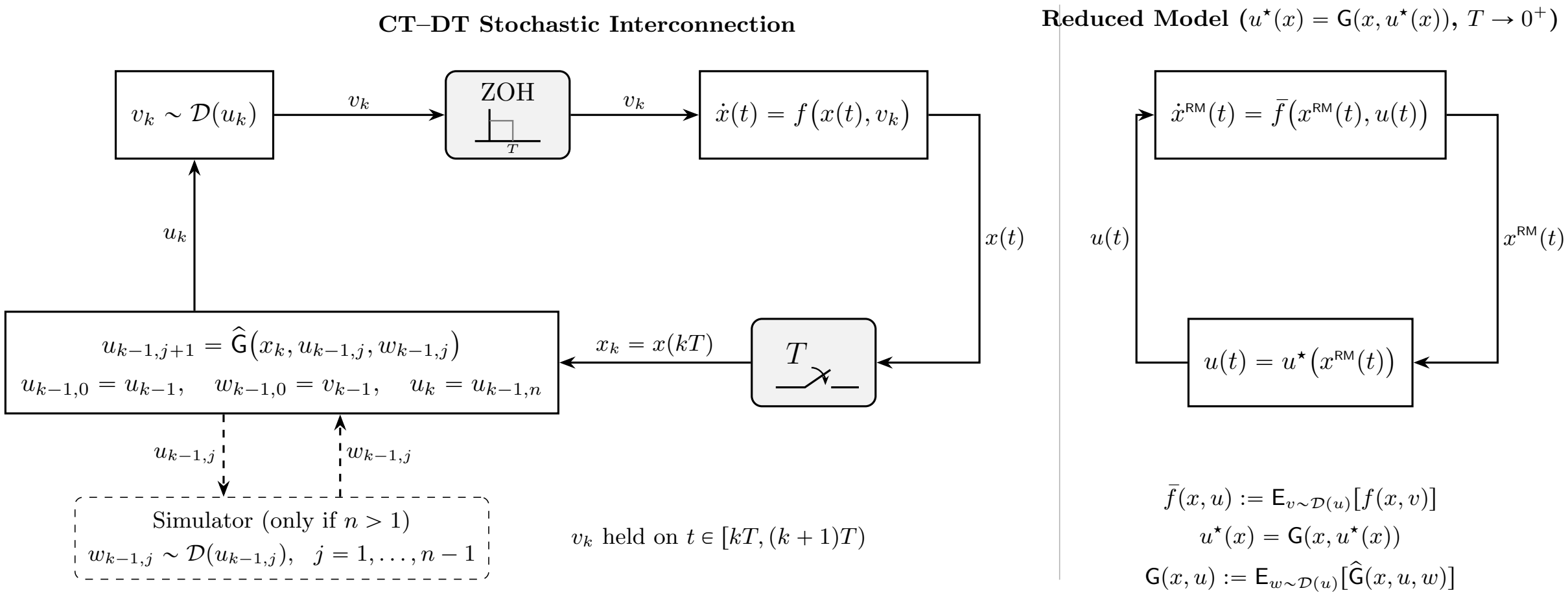

This paper investigates the stability properties of the interconnection between a continuous-time (CT) dynamical system and a discrete-time (DT) system in a stochastic setting. The two systems are interconnected through sampling and zero-order hold mechanisms as follows: at the beginning of each time interval of length $T>0$, the DT system (or controller) samples the state $x$ of the CT system and generates a decision $u$ through $n\geq 1$ successive applications of an algorithmic map. 
This decision, in turn, determines the distribution from which a random input is sampled and subsequently held constant as an input to the CT system throughout the corresponding time interval. In this setup, the DT system represents an algorithm designed to solve a stochastic optimization problem with decision-dependent distributions, associated with the plant. A pictorial description of the architecture of interest to this paper can be found in \Cref{fig:CTDT_diag}.

Such interconnected architectures are especially relevant to applications that can be cast within optimization-based control frameworks, where the DT system aims to solve a (possibly) stochastic optimization problem. Examples include online feedback optimization~\cite{v8Colombino2020,hauswirth2024optimization}, model predictive control~\cite{rawlings2017model,gros2020linear}, control barrier function-based control~\cite{ames2016control,xiao2023safe}, and Lyapunov-based control~\cite{sontag1999stability,primbs1999nonlinear}.
Moreover, this work was particularly motivated by applications in which the randomness injected as input to the CT system depends on the outputs of the controller, as found in power system optimization and transportation networks. In the former, asset owners broadcast price incentives to customers in the distribution network, affecting their power consumption, while in the latter, toll pricing affects vehicle flows on given roads. In both examples, the goal of the algorithm is to produce a ``decision'' (e.g., price incentives or toll fares) that is communicated to the system's population (e.g., users in a power network or drivers entering a given road). The population's responses to this decision then serve as stochastic inputs to the corresponding system. Additional examples include applications in finance and strategic classification.

The following example will be re-visited throughout the paper in order to illustrate the main concepts studied. The example describes a highway corridor using the simplified conservation
structure of continuous-time compartmental traffic models in \cite{coomur15}, restricted to a free-flow operating domain whose capacity and receiving-supply conditions must be checked for a physical deployment. 

\begin{runningexample}{Highway Corridor: Decision Dependent Randomness.}

Consider a highway corridor partitioned into $m\geq2$ cells, each with a toll-controlled on-ramp. Let $N_i(t)$ denote the number of vehicles in
cell $i$ at time instant $t$, $a_i>0$ its free-flow departure rate per vehicle, and
$\theta_i\in[0,1]$ the fraction of departing vehicles that continue to
cell $i+1$; the remaining vehicles leave through an off-ramp. With
upstream inflow $b\geq0$ and admitted on-ramp flow $\lambda_i(t)$,
the traffic dynamics are
\begin{subequations}
\begin{align}
\dot N_1(t)&=b+\lambda_1(t)-a_1N_1(t),\\
\dot N_i(t)&=\theta_{i-1}a_{i-1}N_{i-1}(t)
                +\lambda_i(t)-a_iN_i(t),\quad i=2,\ldots,m.
\end{align}
\label{e:traffic_model}
\end{subequations}
The last cell discharges into an unconstrained downstream sink. This regime requires the stated outflows to remain
below capacity and the total incoming flow at each merge to remain below the receiving cell’s supply. Off-ramp
discharge is assumed unconstrained.

At each sampling instant, the controller outputs on-ramp toll prices $\{p_k\}$.
These prices affect drivers' willingness to enter the corridor, and
hence the distribution of the admitted on-ramp flows. In particular,
relative to nominal tolls $p^\star$ and nominal flows $\lambda^\star$,
we consider the following example of a location-scale population response model:
\begin{equation}
 v_k=\lambda_k-\lambda^\star=-\beta u_k+\gamma_k,
 \qquad u_k=p_k-p^\star,%\qquad \beta>0,
 \label{e:v_loc_traffic}
\end{equation}
where $\beta>0$ is a common toll sensitivity and $\gamma_k$ is a zero-mean demand shock. Thus, the distribution
$\cD(u_k)$ of the physical input $v_k$ depends on the controller's
decision. The realized flow $\lambda_k=\lambda^\star+v_k$ is held
constant throughout the corresponding sampling interval. We assume
that the system operates in a region in which these flows can be fully
admitted, without forming ramp queues.%; this restriction is checked
%explicitly in the numerical example.

\end{runningexample}

Analysis of the stability properties of the stochastic CT-DT interconnection 
rests on drawing an analogy between this architecture  and two-timescale CT systems.
Much like in the literature on two-timescale CT systems, we identify a timescale separation property and formalize the notion of a ``reduced model'' for the interconnected systems.
In particular, the parameters $n$ and $T$ are viewed as those inducing such a separation of timescales, with the DT system playing the role of the ``fast'' system and the CT system that of the ``slow'' system. More precisely, assuming that the averaged stochastic algorithmic map associated with the DT system admits a fixed point $u^\star(x)$, we obtain the reduced model by evaluating the averaged CT dynamics at $u^\star(x)$. This construction is motivated by considering the limiting behavior of the interconnection as $T \to 0^+$ and the stochastic optimization problem of interest is solved exactly.
%$n \to \infty$ and $T \to 0^+$.

\wham{Relevant literature:}

\emph{CT-DT Interconnections.}
The stability of a continuous-time plant under digital control is a central topic in sampled-data systems. For example, conditions under which controllers designed using approximate discrete-time models stabilize the underlying nonlinear sampled-data system are established in~\cite{v8NesicTeel2004}. When the controller itself is an iterative optimizer, its computational state also enters the feedback dynamics; in this case, real-time iterations~\cite{v8DiehlBockSchloder2005} implement approximate optimization updates during operation, while the time-distributed optimization framework in~\cite{v8LiaoMcPherson2020} analyzes the resulting plant--optimizer interconnection, including stability, robustness, and constraint satisfaction. Online feedback optimization provides a related perspective: continuous-time primal--dual dynamics interconnected with a linear plant are analyzed in~\cite{v8Colombino2020,hauswirth2024optimization}; sampled-data counterpart are also considered within the feedback optimization literature~\cite{belgioioso2021sampled,cothren2023perception}.

The deterministic architecture in~\cite{v8ChenBulloDallAnese2026} is the immediate antecedent of the present work: it combines sampling and zero-order hold with $n$ controller iterations per sampling interval. Under contraction of a reduced model, exponential stability is established for sufficiently small sampling periods at every fixed iteration count, including $n=1$. The framework and analysis proposed in the present paper introduces decision-dependent random plant inputs and stochastic algorithmic updates into this architecture. Persistent stochastic errors lead to ultimate bounds on the moments, with deterministic convergence recovered when the noise bounds vanish.

A complementary stochastic sampling problem is studied in~\cite{v8JiaOuyangZhang2026}: actions sampled from a stochastic policy are held between sampling instants, and the resulting state dynamics converge weakly to aggregated dynamics as the sampling mesh vanishes. Our results concern moment bounds at fixed admissible $(n,T)$ for a coupled iterative controller, including reuse of the previous physical sample; the reduced-model deviation bounds established here are asymptotic consequences of those moment bounds.

\emph{Stochastic Optimization with Decision-Dependent Distributions.} The performative prediction framework proposed in~\cite{v8Perdomo2020} distinguishes a decision that is optimal for the distribution it induces from a minimizer of the objective function. Stochastic updates with different deployment schedules are studied in~\cite{v8MendlerDunner2020}, and convergence guarantees for several stochastic first-order and proximal methods under decision-dependent sampling are obtained in~\cite{v8DrusvyatskiyXiao2023}. Conditions and algorithms for minimizing performative risk directly are developed in~\cite{v8MillerPerdomoZrnic2021}, using structured distribution models that include affine location-scale families. The highway response $v=-\beta u+\gamma$ used here is a location-family special case, separating the decision-induced shift from exogenous demand fluctuations; bounded shocks also permit explicit verification of an invariant operating region.

For time-varying problems, expectation and high-probability tracking bounds for online projected gradient updates are derived in~\cite{v8WoodBianchinDallAnese2022} and, more recently, in~\cite{lee2026partially}. Equilibrium existence and deterministic and stochastic algorithms for decision-dependent saddle-point problems are studied in~\cite{v8WoodDallAnese2023}. Constrained stochastic feedback optimization with an algebraic network model is analyzed in~\cite{v8LauandDallAnese2026}, with mean-square tracking bounds accounting for sampling noise, measurement errors, time variation, and surrogate dual constraint sets. A decision coupled to an evolving distribution are studied in~\cite{v8HeBolognani2026}, under contraction assumptions on its discrete-time dynamics, with guarantees for optimization and distribution tracking. While writing this paper, we become aware of the recent work in~\cite{cai2026stochastic}; while the setup in\cite{cai2026stochastic} is markedly different, we acknowledged the formulation of a discrete-time decision-response gradient algorithm. 

These works provide tools for equilibrium seeking and for quantifying distributional feedback. Our focus is the joint behavior of a continuous-time plant and a persistent stochastic optimizer: the  response from a population is a physical input, and that same sample is reused in the next controller update. The comparison recursions account for the resulting dependence and make the sampling period and iteration count explicit.

\wham{Contributions:} The main contributions of the present paper are collected herein. We analyze stochastic sampled-data interconnections in which a decision-dependent physical response is held as the plant input and reused by a controller with a finite iteration budget.

\wham{A.} We generalize the notion of the ``reduced model'' for stochastic CT-DT interconnected systems. 
In particular, this is obtained by considering the ``averaged'' CT system  with decision $u^\star(x)$ applied at all times. In other words, the reduced model is denoted: $\dotxRM = \Expect_{v \sim \cD(u^\star(\xRM))}[f(\xRM,v)]$.

\wham{B.} We identify and differentiate between two different implementation architectures for the CT-DT interconnection.

\par \textbf{Online Implementation:} The controller performs one algorithmic iteration per sampling period, only using realized population response samples $\{v_k\}$ to compute the sequence of decisions $\{u_k\}$.

\par \textbf{Simulation-Based Implementation:} The controller has access to a simulator that generates simulated population responses with  distribution $\cD(u)$ for any $u$ within a sampling period. This allows the DT system to perform more than a single algorithmic iteration when computing decisions.

\wham{C.} Under Lipschitz continuity of $f$, moment bounds on $v$, contraction of the mean algorithmic map $\sfG$, and strong infinitesimal contraction of the RM with the origin as its equilibrium, we show that every fixed $n\geq1$ admits a sufficiently small positive sampling period that guarantees stability of the CT--DT interconnection as described in (i)--(ii). 
When $n$ satisfies an additional condition, we obtain a closed-form expression on these sampling periods.
Whenever the corresponding first-moment comparison matrix is Schur,

\par \textbf{(i)} the state process of the CT system is ultimately bounded in first moment: there exists a constant $\overline{m}< \infty $ such that $\limsup_{k\to \infty} \Expect[\|x(kT) \|_\cX] \leq \overline{m}$ with $\| \cdot\|_\cX$ a general norm on a set $\cX$. Moreover, if the CT-DT interconnection is deterministic, we have that  $\overline{m}= 0$, recovering the results in \cite{v8ChenBulloDallAnese2026}.

\par \textbf{(ii)} the state process has the same asymptotic first-moment bound relative to the RM trajectory:
\[
\limsup_{k\to\infty}\Expect[\|x(kT)-\xRM(kT)\|_\cX]
\leq\overline m.
\]
This is a corollary of (i), since the RM converges to the origin. In the deterministic case the bound vanishes, so 
the actual and RM trajectories approach each other asymptotically. Our analysis compares the trajectory of  the CT--DT interconnection with the one of the RM over each sampling period, and identify four components that contribute to the trajectory distance: (a) the random fluctuation of the state caused by the realized population response; (b) the error of the applied decision relative to the fixed point $u^\star$; (c) the gap between the expected state under random responses and the solution driven by the mean vector field $\barf$; and (d) the effect of holding the decision constant over the sampling period, whereas in the RM the decision $u^\star(\xRM(t))$ varies continuously. 

\wham{D.} We extend the results in contributions C~(i) and (ii) to second moment when the plant-state norm is induced by an inner product and the RM is contractive in that same norm. The norm on the decisions may remain general.

\wham{Organization:}
The remainder of this paper is organized as follows. \Cref{s:Prelim} sets the stage for analysis, by going over the notational conventions used and introducing relevant background on notions for system stability and stochastic optimization with decision-dependent distributions. Following that, \Cref{s:Setup} introduces the CT-DT interconnection to be studied in this paper and its chronology as well as introducing contributions A and B. Technical assumptions are given in \Cref{s:main} along with contributions C and D. Numerical experiments illustrating the theory in  \Cref{s:main} are provided in \Cref{s:exp}, followed by \Cref{s:Conc}, which provides the conclusions of the work. Technical proofs of the results in this paper can be found in the Appendix.

%\clearpage

\section{Mathematical Preliminaries}
\label{s:Prelim}
\subsection{Notation}
% We denote by $\real$, $\real_{>0}$, and $\real_{\geq 0}$ the set of real numbers, positive real numbers and nonnegative real numbers, respectively. Similarly, we define $\mathbb{Z}$, $\mathbb{Z}_{>0}$, and $\mathbb{Z}_{\geq 0}$. 
Given two vectors $x,y\in\real^N$, we write $x\leq y$ and $x\geq y$ to denote inequalities that hold entry-wise. For a matrix  $M \in \mathbb{R}^{N \times N}$, 
we denote 
its spectral radius by $\rho(M): = \max\{|\lambda|\!:  \lambda \in  \operatorname{spec}(M)\}$ where the spectrum $\operatorname{spec}(M)$ is the set of eigenvalues $\lambda$ of $M$, and $|\lambda|$ and $\operatorname{Re}(\lambda)$ denote the absolute value and the real part of $\lambda$, respectively. This matrix is Schur stable if $\rho(M)<1$. Given $\mathcal{X}\subseteq \mathbb{R}^n$, $\mathcal{U}\subseteq \mathbb{R}^m$, and $\mathcal{V}\subseteq \mathbb{R}^q$, we let $\|\cdot\|_{\mathcal{X}}$, $\|\cdot\|_{\mathcal{U}}$, and $\|\cdot\|_{\mathcal{V}}$ denote vector norms on the respective spaces.
We define the matrix norm $\| \cdot\|_{\mathcal{E}_1 \to \mathcal{E}_2}$, $\mathcal{E}_1,\mathcal{E}_2\in\{\mathcal{X},\mathcal{U}, \mathcal{V}\}$, as 
    $\| M\|_{\mathcal{E}_1 \to \mathcal{E}_2}:=\max_{ \|v \|_{\mathcal{E}_1}=1 } \|Mv \|_{\mathcal{E}_2}$. 
If $\mathcal{E}_1=\mathcal{E}_2$, we simply write the matrix norm $\| \cdot\|_{\mathcal{X} \to \mathcal{X}}$ as $\| \cdot\|_\mathcal{X} $, since they are exactly the matrix norms induced by the corresponding vector norms.  We define the induced logarithmic norm (log-norm) $\mu_{\| \cdot\|_\mathcal{X}}(\cdot)$ of matrix $M$ by:
$$
\mu_{\| \cdot\|_\mathcal{X}}(M)=\lim _{h \rightarrow 0^{+}} \frac{\left\|I_n+h M\right\|_\mathcal{X}-1}{h}.
$$

We refer to \cite[Sec.~2.6]{FB:26-CTDS} for the definition and properties of weak pairings. We let $\llbracket \cdot, \cdot
\rrbracket_\mathcal{X}$ denote a weak pairing on $\mathcal{X}$ compatible with the norm $\|\cdot\|_\mathcal{X}$ (such a weak pairing always exists).  Since we only need log-norm and
weak pairing on $\mathcal{X}$, we will omit the sub-index for log-norm and weak pairing throughout this paper.

Given two normed spaces $\left(\mathcal{E}_1,\|\cdot\|_{\mathcal{E}_1}\right),\left(\mathcal{E}_2,\|\cdot\|_{\mathcal{E}_2}\right)$ and  a norm $\|\cdot\|$ on $\mathbb{R}^2$, we say a map $\sfG: \mathcal{E}_1 \rightarrow \mathcal{E}_2$ is Lipschitz with constant $L \geq 0$ if $\left\|\sfG\left(w_1\right)-\sfG\left(w_2\right)\right\|_{\mathcal{E}_2} \leq L\left\|w_1-w_2\right\|_{\mathcal{E}_1}$, for all $w_1, w_2 \in \mathcal{E}_1$. Furthermore, if $\mathcal{E}_1=\mathcal{E}_2$, the map is one-sided Lipschitz with constant $\Tilde{L}$ if $\llbracket \sfG\left(w_1\right)-\sfG\left(w_2\right) ; w_1-w_2 \rrbracket_{\mathcal{E}_1} \leq \Tilde{L}\|w_1-w_2\|_{\mathcal{E}_1}^2$ for all $w_1, w_2 \in \mathcal{E}_1$. The minimal Lipschitz constant and the minimal one-sided Lipschitz constant of the map $w \mapsto \sfG(w)$ are defined by
$$
\begin{aligned}
\Lip_w(\sfG) & :=\sup _{w_1 \neq w_2} \frac{\|\sfG(w_1)-\sfG(w_2)\|_{\mathcal{E}_2}}{\|w_1-w_2\|_{\mathcal{E}_1}} \in \mathbb{R}_{\geq 0} \\
\osLip_w(\sfG) & :=\sup _{w_1 \neq w_2} \frac{\llbracket \sfG(w_1)-\sfG(w_2) ; w_1-w_2 \rrbracket_{\mathcal{E}_1}}{\|w_1-w_2\|^2_{\mathcal{E}_1}} \in \mathbb{R} .
\end{aligned}
$$
Similarly, we say that the map $v\mapsto\sfF(w,v)$ is uniformly Lipschitz over $w$ if $\Lip_v(\sfF)<+\infty$, where 
\begin{align*}
\Lip_v(\sfF) & := \sup_w  \sup _{v_1 \neq v_2} \frac{\|\sfF(w,v_1)-\sfF(w,v_2)\|}{\|v_1-v_2\|}, 
\end{align*}
where the norms are defined appropriately~\cite[Ch.~2]{FB:26-CTDS}.
The map $v\mapsto\sfF(w,v)$ is uniformly one-sided Lipschitz over $w$ if $\osLip_v(\sfF)<+\infty$, where
\begin{align*}
    \osLip_v(\sfF) & :=\sup_w \sup _{v_1 \neq v_2} \frac{\llbracket \sfF(w,v_1)-\sfF(w,v_2) ; v_1-v_2 \rrbracket}{\|v_1-v_2\|^2},
\end{align*}
and the weak pairing and norm are defined consistently.

For two functions $g,h:\cE_1 \to \cE_1$, we use the notation $g(x) = O(h(x))$ whenever there exists a constant $C>0$ such that $\| g(x)\|_{\cE_1}  \leq C \| h(x) \|_{\cE_1}$  for all $x\in\cE_1$.

\subsection{Contractivity and Stability of Dynamical Systems}
Consider a dynamical system $\dot x=\sfF(x)$, where $\sfF:  \mathcal{C} \mapsto \real^n$ is  continuous. Assume that $\mathcal{C} \subseteq \mathbb{R}^n$ is nonempty, closed, and convex, and that it is forward invariant for the dynamics $\dot x=\sfF(x)$, whose flow is defined for all $t\geq0$. Let $t \mapsto \phi (t;x_0)$ be the flow map of the system from an initial point $x(0) := x_0 \in \mathcal{C}$. 
%We give the following definitions of stability and contractivity (and refer the reader to~\cite[Ch.~4]{khalil2002nonlinear} and~\cite[Ch.~3]{FB:26-CTDS} for background and additional details).

The system is called \emph{strongly infinitesimally contracting} with 
    contraction rate $c>0$ if given a norm $\|\cdot\|$ on $\mathbb{R}^n$ with a compatible weak pairing $\llbracket \cdot ; \cdot \rrbracket $, it follows that $\osLip_x(\sfF)\leq -c$.
 % \begin{definition}[Exponential stability]
 % \label{def:ges}
 %      Let $x^* \in \mathcal{C}$ be such that $\sfF(x^*)=0$. The system $\dot x=\sfF(x)$ renders the  equilibrium $x^* \in \mathcal{C}$ globally exponentially stable if there exists a norm $\|\cdot\|$ defined on $\mathcal{C}$ and constants $a  >0$ and $r> 0$ such that  $\|\phi (t;x_0)-x^* \|\leq r \e^{-at}\|x_0-x^* \|, ~\forall~t \geq 0$, and $\forall~x_0 \in \mathcal{C}$. \hfill $\Box$
 % \end{definition}
By~\cite[Theorem~3.7]{FB:26-CTDS}, the vector field $\sfF$ is $c$-strongly
infinitesimally contracting if and only if any two trajectories $\phi
(t;x_0)$ and $\phi (t;y_0)$ of the system $\dot x=\sfF(x)$ satisfy $\|\phi
(t;x_0)-\phi (t;y_0) \|\leq \e^{-ct}\|x_0-y_0 \|$, for all $t \geq 0$. In
addition, if $\sfF$ is $c$-strongly infinitesimally contracting, then there
exists a unique equilibrium $x^*$ that is globally exponentially stable at
rate $c$, that is, $\|\phi (t;x_0)-x^* \|\leq r \e^{-ct}\|x_0-x^* \|, ~\forall~t \geq 0$, and for all $x_0 \in \mathcal{C}$ and a given $r>0$.

Now,  consider a discrete-time dynamical system $x_{k+1} =\sfG(x_{k})$, $k \in \mathbb{N}$, where $\sfG:  \mathbb{R}^n \mapsto \mathbb{R}^n$ is  Lipschitz continuous. Given a norm $\|\cdot\|$ on $\mathbb{R}^n$, the system $x_{k+1} =\sfG(x_{k})$ is called \emph{contracting} (in discrete time) if $\Lip_x(\sfG) <1$.

\subsection{Decision-Dependent Stochastic Optimization and Algorithmic Equilibria}

% We collect a summary of concepts related to stochastic optimization with decision dependent distributions that the DT system aims to solve. 

At any given instant, we let $x\in\cX\subseteq \real^n$ denote the CT system and $u\in\cU\subseteq\real^m$ denote the decision sent to the population. 
The population response associated to this decision is a random vector $v\in\cV\subseteq\real^q$ with distribution
$v\sim\cD(u)
$,
where $\cD:\cU\to\cP(\cV)$ is a distributional map and $\cP(\cV)$ denotes the set of Radon probability measures on $\cV$ with finite first moment.

In the setting of this paper, the decisions generated by the DT system aim to approximate solutions to stochastic optimization problems with parameter-dependent distributions.
One example is the following constrained optimization problem:
\begin{subequations}\label{eq:ddso}
\begin{align}
    u^{\mathrm{PO}}(x)\in\argmin_{u\in\cU}\quad
    & J(x,u):=\Expect_{v\sim\cD(u)}[\ell(x,u,v)] \label{eq:ddso_cost}\\
    \text{subject to}\quad
    & G_i(x,u):=\Expect_{v\sim\cD(u)}[g_i(x,u,v)]\le 0,
    \qquad i=1,\ldots,p. \label{eq:ddso_constraints}
\end{align}
\end{subequations}
in which the solution $ u^{\mathrm{PO}}(x)$ is referred to as a performatively optimal decision \cite{v8WoodDallAnese2023,v8Perdomo2020}.
The essential feature is that the distribution inside the expectation depends on the same decision variable over which the optimization is performed.

A different notion of solution arises when the distribution is treated as fixed while optimizing the decision so that the resulting solution is optimal with respect to the distribution that it induces. This is known as a performatively stable decision,  and it satisfies
\begin{subequations}\label{eq:ddso_s}
\begin{align}
   u^{\mathrm{PS}}(x)\in\argmin_{u\in\cU}\quad
    & J(x,u):=\Expect_{v\sim\cD(u^{\mathrm{PS}}(x))}[\ell(x,u,v)] \label{eq:ps_cost}\\
    \text{subject to}\quad
    & G_i(x,u):=\Expect_{v\sim\cD(u^{\mathrm{PS}}(x))}[g_i(x,u,v)]\le 0,
    \qquad i=1,\ldots,p. \label{eq:ps_equilibrium}
\end{align}
\end{subequations}
In general, $u^{\mathrm{PO}}(x)$ and $u^{\mathrm{PS}}(x)$ need not coincide, and choosing which type of solution the DT system aims to approximate is a matter of algorithm design.

Decision-dependent randomness can destroy convexity of the expected objective even when the loss is convex for every  realization of $v$; in saddle-point problems the expected objective need not remain convex--concave. The previous work~\cite{v8WoodDallAnese2023} studies the latter setting and provides conditions for existence of equilibrium points together with deterministic and stochastic algorithms. Seeking a performative optimum requires accounting for the distribution's response to the decision, while algorithms that optimize against a frozen distribution naturally target performatively stable points under the corresponding convergence conditions~\cite{v8Perdomo2020,v8MillerPerdomoZrnic2021}.

In this paper, our analysis does not require a particular solution concept. Instead, we formulate the controller in terms of the stochastic algorithmic map:
\[
\widehat{\sfG}:\cX\times\cU\times\cV\to \cU %\blue{\real^m}
\]
The map is jointly Borel measurable, and its expectation is assumed finite.
%Its domain-preservation requirement \rd{(CL: what requirement?)} is imposed on samples compatible with the current decision, as specified in \Cref{s:Setup}.} 
Its associated mean map is
\begin{equation}\label{eq:mean_algorithmic_map}
    \sfG(x,u)
    :=
    \Expect_{w\sim\cD(u)}
    [\widehat{\sfG}(x,u,w)].
\end{equation}
with $w$ denoting a generic sample of the decision-dependent random variable used by the algorithm.

%In the implementation introduced below, the first algorithmic sample is identified with the observed physical population response, while any subsequent samples are additional oracle queries. 

For each fixed $x$, the target feedback decision $u^\star(x)$ is defined as the fixed point of the mean algorithmic map,
\begin{equation}\label{eq:z_star_fixed_point}
    u^\star(x)\in\fix(\sfG(x,\cdot)),
    \qquad
    u^\star(x)=\sfG(x,u^\star(x)).
\end{equation}
Depending on the algorithm, $u^\star(x)$ may coincide with the performative optimum $u^{\mathrm{PO}}(x)$ or with a performatively stable decision $u^{\mathrm{PS}}(x)$. Our stability analysis  only requires the fixed-point property in \eqref{eq:z_star_fixed_point} and contraction of the mean map.%; it does not require $u^\star(x)$ to solve \eqref{eq:ddso}.

\begin{runningexample}{Highway Corridor: Stochastic Optimization.}
In order to compute the decisions (on-ramp toll prices) for this example, the controller uses the following objective without constraints
\[
\begin{aligned}
J(x,u) &= \Expect_{v \sim \cD(u)}[\ell(x,u,v)]
\\
 \ell(x,u,v)
 &=\frac r2\|u\|_2^2-c\,x^\transpose u-s\,u^\transpose v,
 \qquad r,c,s>0,
 \end{aligned}
\]
where the CT system's state $x=N-N^\star$ represents the deviation of cell accumulations
from a nominal equilibrium $N^\star$ and $v \sim \cD(u)$ denotes a sample of the population response. The quadratic term penalizes departures from the nominal
tolls, while the remaining terms balance toll decisions against traffic
accumulations and realized ramp inflows. 

We use stochastic gradient samples that treat the response distribution as fixed; that is, they ignore the dependence of $\cD(u)$ on $u$.
For a generic sample $v\sim\cD(u)$, the stochastic algorithmic map is
\[
 \widehat{\sfG}(x,u,v)
 :=u-\eta\nabla_u\ell(x,u,v)
 =u-\eta(ru-cx-sv).
\]
The above update rule targets the performatively stable equilibrium point associated with the problem; it is generally not a  gradient descent update for the full decision-dependent objective $J$.

Since $v$ is assumed to result from the location-scale model \eqref{e:v_loc_traffic}, it follows that $\Expect_{v\sim\cD(u)}[v]=-\beta u$, yielding the associated mean algorithmic map:
\begin{equation}
 \sfG(x,u)=(1-\eta(r+s\beta))u+\eta cx \, .
 \label{e:mean_G_exam}
\end{equation}

The above map is contractive in $u$ with
coefficient $\rho=1-\eta(r+s\beta)\in(0,1)$, provided $0<\eta<2/(r+s\beta)$.
Moreover, its fixed point is
$
 u^\star(x)=cx/(r+s\beta)$,
which coincides with the performatively stable solution $ u^{\mathrm{PS}}(x)$ of the 
stochastic optimization problem in \eqref{eq:ddso_s}.

We show next that a sample-based gradient algorithm with equilibrium $u^{\mathrm{PO}}(x)$ requires knowledge of the mean response map; derivative-free methods can approximate performatively optimal points without such knowledge~\cite{v8WoodDallAnese2023}. In view of the disturbance model in \eqref{e:v_loc_traffic}, the expected objective admits the closed-form expression
\[
 J(x,u)=\left(\frac r2+s\beta\right)\|u\|_2^2-cx^\transpose u
 \]
Its gradient and minimizer are
\[
\nabla_uJ(x,u)=(r+2s\beta)u-cx,\qquad
u^{\mathrm{PO}}(x)=\frac{c}{r+2s\beta}x.
\]
Thus the performatively optimal decision differs from $u^{\mathrm{PS}}(x)$. With knowledge of the response coefficient $\beta$, the deterministic gradient map
\[
\sfG^{\mathrm{PO}}(x,u)=\bigl(1-\eta(r+2s\beta)\bigr)u+\eta cx
\]
has equilibrium $u^{\mathrm{PO}}(x)$ and is contractive for $0<\eta<2/(r+2s\beta)$.

\end{runningexample}

\clearpage
\section{Problem Setup}
\label{s:Setup}
\subsection{Stochastic CT-DT Interconnection}

Throughout the analysis, $\cX$ and $\cU$ are nonempty closed convex domains. The physical and averaged flows used below, including the reduced model, are assumed to be defined for all nonnegative times and to remain in $\cX$ for the inputs and initial conditions under consideration; the stochastic algorithmic map satisfies $\widehat{\sfG}(x,u,w)\in\cU$ for every $x\in\cX$, $u\in\cU$, and $w\in\operatorname{supp}\cD(u)\cap\cV$. 
%The latter condition is uniform in $x$, so it also covers the first update when the sampled state depends on the reused response \rd{CL: Not sure if we can have this here since the 2 implementation philosophies were not introduced yet}. 
Closed convexity of $\cU$ then ensures that the mean map is $\cU$-valued. These domain conditions must be verified when the assumptions are imposed only on a restricted operating region.

For a fixed sampling period $T > 0$, the initial state of the CT is $x_0 \in \cX$ and the controller is initialized at $u_0 \in \cU$. Every new physical response is drawn with  law $\cD(u_k)$. At each time $t_k = kT$ with $k\geq 1$, the controller uses its previously computed decision $u_{k-1}$, the associated population response $v_{k-1}$
and the sampled state $x_k = x(kT)$ available at the time to compute the decision $u_k$. This decision then induces the population's response $v_k \sim \cD(u_k)$, which is applied as input to the CT system during the interval $[kT,(k+1)T)$, yielding the next sampled state $x_{k+1} = x((k+1)T)$.

In our formulation, the DT system may compute the decisions in two regimes, depending upon knowledge of the distributional map $\cD$.

\whamb \emph{Online Computation $(n=1)$.} For the online computation regime, the controller uses the observed population response and performs a single algorithmic iteration to compute the next decision. At time $t_k$, the  algorithmic output $u_k$ is computed from
\[
    u_{k}
    =
    \widehat{\sfG}(x_k,u_{k-1},v_{k-1}) \, , \qquad 
    v_{k-1}
    %=w_{k-1,0}
    \sim\cD(u_{k-1}) \, .
\]
Then, the current population response is obtained via
$
    v_k \sim\cD(u_k)
$,
and this same realization is used in
\[
    \dot x(t)=f(x(t),v_k),
    \qquad t\in[kT,(k+1)T),
\]
Thus, the chronology is
\[
    (x_k,u_{k-1},v_{k-1})
    \longrightarrow
    u_k
     \longrightarrow
    v_k
    \longrightarrow
    x_{k+1}
    % \begin{cases}
    %     x_{k+1},\\
    %     u_{k+1},
    % \end{cases}
\]
and the stochastic sample used by the optimization algorithm at the current interval is exactly the observed physical response at the previous interval.

\whamb \emph{Simulation-Based Computation $(n>1)$.}
This computation regime uses multiple algorithmic iterations and requires a simulator that generates samples with law $\cD(u)$ for each decision $u$. An approximate simulator is not automatically covered by this model: the resulting stochastic perturbations of the mean map would still need to satisfy the conditional bounds in (A2). Similarly to the online computation regime, the 
first algorithmic iteration
uses the observed population response,
\[
    u_{k-1,1}
    =
    \widehat{\sfG}(x_k,u_{k-1},v_{k-1}),
    \qquad
    v_{k-1}=w_{k-1,0}\sim\cD(u_{k-1}).
\]
The remaining $n-1$  steps use additional simulated samples with the sampled state $x_k$ held fixed throughout:
\[ 
\begin{aligned}
    w_{k-1,1}&\sim\cD(u_{k-1,1}),
    &u_{k-1,2}&=\widehat{\sfG}(x_k,u_{k-1,1},w_{k-1,1}),\\
    &\ \vdotswithin{\sim}
    &&\ \vdotswithin{=}\\
    w_{k-1,n-1}&\sim\cD(u_{k-1,n-1}),
    &u_{k}=u_{k-1,n}
    &=\widehat{\sfG}(x_k,u_{k-1,n-1},w_{k-1,n-1}).
\end{aligned}
\]
Hence,
\[
\begin{aligned}
    (x_k,u_{k-1},v_{k-1})
    &
    %\longrightarrow
   % v_{k-1}=w_{k-1,0}
    \longrightarrow
    u_{k-1,1}
    \longrightarrow
    w_{k-1,1}
    \longrightarrow
    \cdots
    \longrightarrow
    w_{k-1,n-1}
    \longrightarrow
    u_{k},
\end{aligned}
\]
while the physical plant evolves from $x_k$ to $x_{k+1}$ under the realization $v_k \sim \cD(u_k)$. Therefore, this computation regime requires access to $n-1$ additional samples from the decision-dependent distribution, for example through a simulator, generative model, or another sampling mechanism that does not require applying the intermediate decisions to the physical plant.

The complete CT-DT stochastic interconnection can be therefore written for any $n\geq 1$ as
\begin{subequations}\label{eq:ctdt_interconnection}
\begin{align}
    u_{k-1,0}&=u_{k-1}, \label{eq:ctdt_interconnection_init}\\
    w_{k-1,j}&\sim\cD(u_{k-1,j}),
    &&j=0,\ldots,n-1, \label{eq:ctdt_interconnection_oracle}\\
    u_{k-1,j+1}&=\widehat{\sfG}(x_k,u_{k-1,j},w_{k-1,j}),
    &&j=0,\ldots,n-1, \label{eq:ctdt_interconnection_dt}\\
    u_{k}&=u_{k-1,n}. \label{eq:ctdt_interconnection_output} \\
        v_{k}&\sim\cD(u_{k}),\qquad w_{k,0}=v_{k}, \label{eq:ctdt_interconnection_population}\\
    \dot x(t)&=f(x(t),v_k),
    &&t\in[kT,(k+1)T), \label{eq:ctdt_interconnection_ct}
\end{align}
\end{subequations}

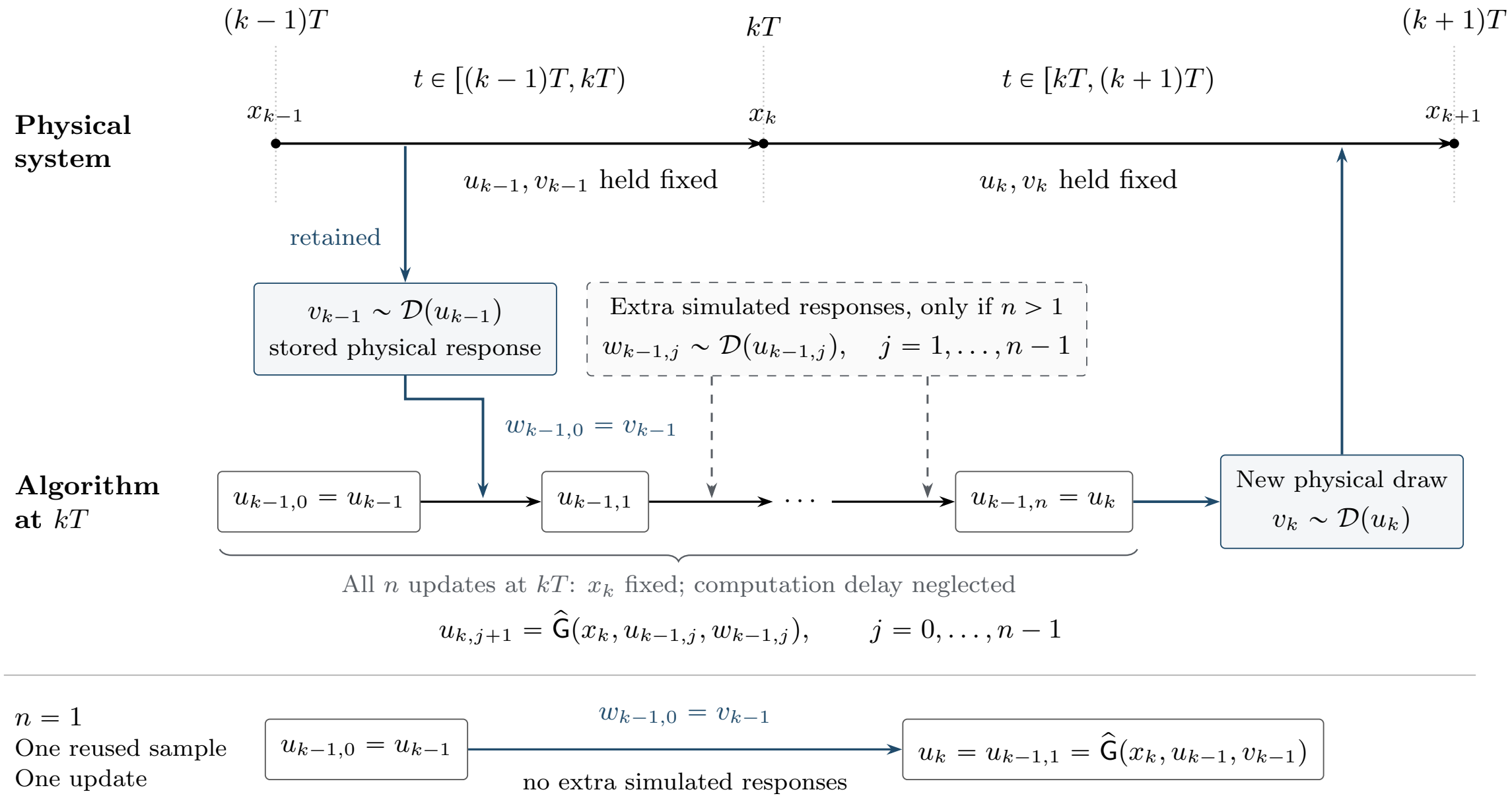
\begin{figure}[b!]
  \centering
  \resizebox{.9\linewidth}{!}{\definecolor{chronologyblue}{RGB}{32,75,107}
\definecolor{chronologygray}{RGB}{88,93,99}

\begin{tikzpicture}[
  x=1cm,y=1cm,font=\small,
  >={Stealth[length=1.8mm,width=1.25mm]},
  evolution/.style={->,line width=0.8pt},
  update/.style={->,line width=0.7pt},
  shared/.style={->,draw=chronologyblue,line width=0.85pt},
  oracle/.style={->,draw=chronologygray,dashed,line width=0.65pt},
  iterate/.style={draw=black!65,rounded corners=1.5pt,
    fill=white,minimum height=7mm,inner xsep=5pt},
  sample/.style={draw=chronologyblue,fill=chronologyblue!5,
    rounded corners=1.5pt,align=center,inner sep=5pt},
  guide/.style={draw=black!25,densely dotted,line width=0.5pt}
]
  % Physical time: both the preceding and current sampling periods.
  \node[anchor=west,align=left] at (0,4.80)
    {\textbf{Physical}\\\textbf{system}};
  \foreach \a in {3.15,8.8,16.8}
    \draw[guide] (\a,4.12) -- (\a,5.93);
  \node[above] at (3.15,5.93) {$(k-1)T$};
  \node[above] at (8.8,5.93) {$kT$};
  \node[above] at (16.8,5.93) {$(k+1)T$};
  \draw[evolution] (3.15,4.80) -- (8.8,4.80);
  \draw[evolution] (8.8,4.80) -- (16.8,4.80);
  \foreach \a in {3.15,8.8,16.8}
    \fill (\a,4.80) circle (1.6pt);
  \node[above=3pt] at (3.15,4.80) {$x_{k-1}$};
  \node[above=3pt] at (8.8,4.80) {$x_k$};
  \node[above=3pt] at (16.8,4.80) {$x_{k+1}$};
  \node at (5.98,5.53) {$t\in[(k-1)T,kT)$};
  \node at (12.80,5.53) {$t\in[kT,(k+1)T)$};
  \node[below=5pt] at (6.80,4.80) {$u_{k-1},v_{k-1}$ held fixed};
  \node[below=5pt] at (12.45,4.80) {$u_k,v_k$ held fixed};

  % The first sample is a stored response, drawn in the preceding period.
  \node[sample] (previoussample) at (4.65,2.65)
    {$v_{k-1}\sim\mathcal D(u_{k-1})$\\[1pt]
     {\footnotesize stored physical response}};
  \draw[shared] (4.65,4.77) -- (previoussample.north);
  \node[anchor=east,text=chronologyblue,font=\footnotesize]
    at (4.50,3.72) {retained};

  % These extra draws exist only for n>1 and never drive the plant.
  \node[draw=chronologygray,dashed,rounded corners=1.5pt,
    fill=black!2,align=center,inner sep=5pt] (extras) at (9.65,2.65)
    {{\footnotesize Extra simulated responses, only if $n>1$}\\[2pt]
     $w_{k-1,j}\sim\mathcal D(u_{k-1,j}),\quad j=1,\ldots,n-1$};

  % Expanded event order at kT. This row is not a physical time axis.
  \node[anchor=west,align=left] at (0,0.65)
    {\textbf{Algorithm}\\\textbf{at $kT$}};
  \node[iterate] (u0) at (3.65,0.65) {$u_{k-1,0}=u_{k-1}$};
  \node[iterate] (u1) at (6.85,0.65) {$u_{k-1,1}$};
  \node (dots) at (9.25,0.65) {$\cdots$};
  \node[iterate] (un) at (12.05,0.65) {$u_{k-1,n}=u_k$};
  \draw[update] (u0.east) -- (u1.west);
  \draw[update] (u1.east) -- (dots.west);
  \draw[update] (dots.east) -- (un.west);
  \draw[shared] (previoussample.south) -- (4.65,1.84)
    -- (5.55,1.84) -- (5.55,0.69);
  \node[anchor=west,text=chronologyblue] at (5.68,1.48)
    {$w_{k-1,0}=v_{k-1}$};
  \draw[oracle] ([xshift=-1.45cm]extras.south) -- (8.20,0.69);
  \draw[oracle] ([xshift=1.05cm]extras.south) -- (10.70,0.69);

  % The new physical draw occurs only after the controller batch finishes.
  \node[sample] (newsample) at (15.50,0.65)
    {{\footnotesize New physical draw}\\[2pt]
     $v_k\sim\mathcal D(u_k)$};
  \draw[shared] (un.east) -- (newsample.west);
  \draw[shared] (newsample.north) -- (15.50,4.76);

  \draw[decorate,decoration={brace,mirror,amplitude=4pt},
    draw=chronologygray,line width=0.5pt]
    (2.50,0.10) -- (13.13,0.10);
  \node[anchor=north,font=\footnotesize,text=chronologygray]
    at (7.82,-0.08)
    {All $n$ updates at $kT$: $x_k$ fixed; computation delay neglected};
  \node at (8.65,-0.81)
    {$u_{k,j+1}=\widehat{\mathsf G}(x_k,u_{k-1,j},w_{k-1,j}),
      \qquad j=0,\ldots,n-1$};

  % n=1 still has a new physical draw after the sole controller update.
  \draw[draw=black!25,line width=0.5pt] (0,-1.36) -- (17.05,-1.36);
  \node[anchor=west,align=left] at (0,-2.22)
    {\textbf{$n=1$}\\[-1pt]{\footnotesize One reused sample}\\[-1pt]
     {\footnotesize One update}};
  \node[iterate] (single0) at (4.20,-2.22) {$u_{k-1,0}=u_{k-1}$};
  \node[iterate] (single1) at (12.85,-2.22)
    {$u_k = u_{k-1,1}=\widehat{\mathsf G}(x_k,u_{k-1},v_{k-1})$};
  \draw[update,draw=chronologyblue] (single0.east) --
    node[above=4pt,text=chronologyblue] {$w_{k-1,0}=v_{k-1}$}
    node[below=4pt,font=\footnotesize] {no extra simulated responses}
    (single1.west);
\end{tikzpicture}}
  \caption{Chronology of the full stochastic CT-DT interconnection across two sampling period. 
  % At time $kT$, the
  % controller uses the measured state $x_k$, initializes
  % $u_{k-1,0}=u_{k-1}$, and reuses the realized physical response associated with the previous time interval through
  % $w_{k-1,0}=v_{k-1}$. When $n>1$, the remaining updates use fresh oracle
  % samples $w_{k,j}\sim\mathcal D(u_{k,j})$, $j=1,\ldots,n-1$.
  % All $n$ updates use $x_k$ and produce $u_{k,n}=u_k$ before the new
  % physical draw $v_k\sim\mathcal D(u_k)$. The physical system then
  % evolves over $[kT,(k+1)T)$ with $u_k$ and $v_k$ held fixed; $v_k$ is
  % retained for the next controller batch. The algorithmic row shows
  % event order at $kT$, with computation delay neglected. Solid blue
  % arrows indicate physical-sample flow and reuse; dashed arrows
  % indicate extra oracle samples. For $n=1$, the sole controller update
  % uses $v_{k-1}$, and a new physical draw $v_k$ still follows.
  }
  \label{fig:unified-stochastic-chronology}
\end{figure}

Figure~\ref{fig:unified-stochastic-chronology} summarizes this chronology
within sampling periods. Most importantly, the formulation in \eqref{eq:ctdt_interconnection} gives a single model and a single stability analysis for all $n\geq1$.

\subsection{Reduced continuous-time model as a mean vector field}

We now turn to the formalization of the notion of the reduced model (RM) for the stochastic CT-DT interconnection.

Analogously to the model introduced in \cite{v8ChenBulloDallAnese2026} for deterministic interconnections, the RM in our setting is viewed as an idealized averaged system in which the DT system (controller) operates at the equilibrium of its mean algorithmic map and the sampling  of the CT system is instantaneous. This is motivated by the limiting regime in which $T\to0^+$ and the stochastic optimization problem is solved exactly. We note that this motivation is not a joint-limit approximation theorem: with persistent stochasticity in the algorithm, increasing $n$ alone need not drive the controller to the fixed point of its mean map.

The first step in obtaining the RM is to consider the \emph{mean vector field} of the CT system induced by the population response:
\begin{equation}\label{eq:bar_f}
    \bar f(x,u)
    :=\Expect_{v\sim\cD(u)}[f(x,v)].
\end{equation}

For any fixed state $x$, the mean algorithmic map $\sfG(x,\cdot)$ is assumed to admit a fixed point $u^\star(x)$. Since our implementation uses stochastic algorithmic updates, the sequence of decisions is not guaranteed to converge to $u^\star(x)$ almost surely, but it is expected to reach a neighborhood of this equilibrium based upon the assumptions we impose. Assuming that the averaged plant operates at this equilibrium point, the RM is given by
\begin{equation}\label{eq:reduced_model}
    \dotxRM
    =\barF(\xRM)
    :=\bar f(\xRM,u^\star(\xRM))
    =\Expect_{v\sim\cD(u^\star(\xRM))}[f(\xRM,v)].
\end{equation}

% This reduced model plays the same role as the limiting closed-loop system in the CT--DT interconnnected system in~\cite{v8ChenBulloDallAnese2026}. It captures the ideal behavior obtained when the discrete-time algorithm reaches the equilibrium of its mean map and when the population response is represented by its mean effect on the plant.

The central analytical objective of this paper is to infer properties of the CT--DT stochastic interconnection \eqref{eq:ctdt_interconnection} from properties of the reduced continuous-time system \eqref{eq:reduced_model}. In particular, if \eqref{eq:reduced_model} is contractive or incrementally stable, then we seek explicit bounds showing that \eqref{eq:ctdt_interconnection} remains practically stable when $T$ is small.

\begin{runningexample}{Highway Corridor: CT–DT Interconnection and Reduced Model.}
Let $x=N-N^\star$, $u=p-p^\star$, $v=\lambda-\lambda^\star$ where 
the nominal accumulations $N^\star$, toll prices $p^\star$, and ramp flows $\lambda^\star$
 satisfy the equilibrium equations of the traffic model \eqref{e:traffic_model}.
The CT plant dynamics are given by
\begin{equation}
 \dot x(t)=Ax(t)+v_k,\qquad t\in[kT,(k+1)T),
 \label{e:CT_dyn_exam}
\end{equation}
where $A_{ii}=-a_i$, $A_{i,i-1}=\theta_{i-1}a_{i-1}$ for
$i=2,\ldots,m$, and all other entries of $A$ are zero.

At time $t_k=kT$, the controller observes the sampled state $x_k$ and
the population response associated with the previous sampling interval $v_{k-1}$. Starting from
$u_{k-1,0}=u_{k-1}$ and $w_{k-1,0}=v_{k-1}$, it implements the update rule
\[
 u_{k-1,j+1}
 =u_{k-1,j}-\eta(ru_{k-1,j}-cx_k-sw_{k-1,j}),
 \qquad j=0,\ldots,n-1.
\]
For $j\geq1$, the samples $w_{k-1,j}\sim\cD(u_{k-1,j})$ are drawn
from a simulator, while realized
physical population response is used for $j=0$. Once $u_k=u_{k-1,n}$ has been computed, the new
realized physical response $v_k\sim\cD(u_k)$ is obtained from the model \eqref{e:v_loc_traffic} and held constant as input to the CT system over
$[kT,(k+1)T)$, yielding $x_{k+1}=x((k+1)T)$.

In view of the CT model \eqref{e:CT_dyn_exam} and the disturbance model in \eqref{e:v_loc_traffic},  the averaged plant vector field for the highway corridor model satisfies
\[
 \barf(x,u)=\Expect_{v\sim\cD(u)}[Ax+v]=Ax-\beta u.
\]
Recall that our controller computed its outputs based upon  
a  stochastic gradient descent update rule with mean algorithm map \eqref{e:mean_G_exam}. 
Letting $\xi=c/(r+s\beta)$, its equilibrium  is $u^\star(x)=\xi x$. Plugging this identity into the above averaged plant model yields a representation for the reduced model
\[
 \dotxRM=\barF(\xRM),\qquad
 \barF(x)=(A-\beta \xi I)x.
\]

Now, let
$
 \kappa=\min\{a_1,a_2-\theta_1a_1,\ldots,
                   a_m-\theta_{m-1}a_{m-1}\}
$.
If $\kappa>0$, the logarithmic norm induced by $\|\cdot\|_\infty$
satisfies
\[
 \mu_\infty(A-\beta \xi I)=-\kappa-\beta \xi.
\]
Consequently, the reduced model is strongly infinitesimally
contracting with rate $\zeta=\kappa+\beta \xi>0$ and with the origin as its equilibrium.
\end{runningexample}

%\clearpage

\section{Main Results}
\label{s:main}

\subsection{Assumptions}
We begin by summarizing the assumptions imposed throughout the rest of the paper.
\wham{(A1)}
The map $x\mapsto f(x,v)$ is uniformly Lipschitz over $\cV$, and the map $v\mapsto f(x,v)$ is uniformly Lipschitz over $\cX$. In particular, for any $x,x'\in\cX$ and $v,v'\in\cV$,
\[
\|f(x,v)-f(x',v')\|_\cX
\leq L_f\|x-x'\|_\cX+L_f\|v-v'\|_\cV.
\]

\wham{(A2)}
The mean algorithmic map $\sfG$ in \eqref{eq:mean_algorithmic_map} is contractive in its decision argument and Lipschitz in the state argument: there exist $\rho\in[0,1)$ and $L_{G,x}<\infty$ such that, for all $x,x'\in\cX$ and $u,u'\in\cU$,
\begin{align}
    \|\sfG(x,u)-\sfG(x,u')\|_\cU
    &\leq \rho\|u-u'\|_\cU, \label{eq:A2_contraction}\\
    \|\sfG(x,u)-\sfG(x',u)\|_\cU
    &\leq L_{G,x}\|x-x'\|_\cX. \label{eq:A2_state_lipschitz}
\end{align}
Moreover, there exists $\sigma_G<\infty$ such that
\begin{equation}\label{eq:A2_oracle}
    %\Expect[\Delta(x_k,u_{k,j},w_{k,j})\mid\cH_{k,j}]=0,
 %   \qquad
    \Expect[\|\Delta(x_{k+1},u_{k,j},w_{k,j})\|_\cU^2\mid\cH_{k,j}]
    \leq \sigma_G^2 \, ,
\end{equation}
in which 
\begin{equation}\label{eq:oracle_error_def}
    \Delta(x_{k+1},u_{k,j},w_{k,j})
    :=
    \widehat{\sfG}(x_{k+1},u_{k,j},w_{k,j})-\sfG(x_{k+1},u_{k,j}),
\end{equation}
and with $\mathcal{H}_{k,j}$ denoting the information available immediately before drawing $w_{k,j}$.

% \wham{Note: We might even assume something like: $\Expect[\|\Delta_{k,j}\|_\cU^2\mid\mathcal{H}_{k,j}]
%     \leq \sigma_G^2 (\| u\|_\cU + \| x\|_\cX+1)$}

\wham{(A3)}
For any $u\in\cU$, the population response admits the representation
$v\overset{d}{=}\nu(u,\gamma)$, where $\gamma\sim\pi$ and the stationary law $\pi$ does not depend on $u$. Define
\[
    \bar\nu(u):=\Expect_\gamma[\nu(u,\gamma)].
\]
There exist constants $\sigma_v,L_\nu<\infty$ such that, for all $u,u'\in\cU$,
\begin{align}
    \Expect[\|\nu(u,\gamma)-\nu(u',\gamma)\|_\cV^2]
    &\leq L_\nu^2\|u-u'\|_\cU^2, \label{e:Phi_Lip}\\
    \Expect[\|\nu(u,\gamma)-\bar\nu(u)\|_\cV^2]
    &\leq \sigma_v^2. \label{eq:centered_population_variance}
\end{align}
We additionally assume $\Expect[\|\nu(u_{\mathrm{ref}},\gamma)\|_\cV^2]<\infty$ for some fixed $u_{\mathrm{ref}}\in\cU$. 

\wham{(A4)}
The reduced vector field $\barF$ is $\zeta$-strongly infinitesimally contracting with respect to $\|\cdot\|_\cX$: there exists $\zeta>0$ such that
$\osLip_x(\barF)\leq-\zeta$.

\wham{(A5)}
There exists $\sigma_f\geq0$ such that, for all $x\in\cX$ and $u\in\cU$,
\begin{equation}
    \Expect_{v\sim\cD(u)}
    [\|f(x,v)-\barf(x,u)\|_\cX^2]
    \leq \sigma_f^2.
    \label{e:var_F}
\end{equation}

Assumptions (A1), (A2), and (A4) are analogous to conditions used for the deterministic interconnection in \cite{v8ChenBulloDallAnese2026}. Assumption (A3) represents the response as $v=\nu(u,\gamma)$, where the randomness $\gamma$ does not depend on $u$, and requires $\nu$ to be Lipschitz in $u$ in mean square. This implies that $\cD$ is Lipschitz in both the Wasserstein-2 and Wasserstein-1 distances with constant $L_\nu$. The works \cite{v8WoodBianchinDallAnese2022,v8WoodDallAnese2023} assume Lipschitz continuity of $\cD$ in the Wasserstein-1 distance, which constrains only the distributions of the responses; (A3) is stronger, since it imposes conditions on the map $\nu$ itself and adds a bound on the variance of $v$. The current version of \cite{v8LauandDallAnese2026} instead assumes that $\nu$ is Lipschitz in $u$ in the fourth moment, together with a uniform bound on the fourth moment of $v$, which requires a bounded set of decisions. Because our second-moment bound is centered, it allows location shifts such as $v=-\beta u+\gamma$, whose mean grows without bound when the set of decisions is unbounded. On bounded sets of decisions, such models also satisfy uniform moment bounds.
We impose a bound on the second moment of $v$ only at a fixed reference decision $u_{\mathrm{ref}}\in\cU$; together with \eqref{e:Phi_Lip}, this gives a finite second moment at every $u\in\cU$ without requiring $0\in\cU$.

Overall, our setting is more general than the one in \cite{v8ChenBulloDallAnese2026}. In particular, while this previous work considers the special case in which $v_k=u_k$, our framework also accommodates deterministic mappings between $v_k$ and $u_k$, provided the conditions in (A1)--(A5) are satisfied. In such settings, $\sigma_G=\sigma_f=\sigma_v=0$. Moreover, our assumptions cover the special case of decision-independent stochasticity such as i.i.d. noise, for which $L_\nu=0$. In particular, when $L_\nu=0$, the response distribution is the same at every decision: it is the distribution of $\nu(u_{\mathrm{ref}},\gamma)$ with $\gamma\sim\pi$. This need not equal the stationary distribution $\pi$.

The next lemma summarizes consequences of (A1)--(A3). Parts (i)--(ii) follow from the Lipschitz assumptions and the common-randomness coupling in (A3), while part (iii) follows from the contraction of the mean algorithmic map and its Lipschitz dependence on the state.
\begin{lemma}
\label[lemma]{t:Lip_conseq}
Under (A1) -- (A3), we have the following: for $L_{\bar f}>0$, all $x,x' \in\cX$ and all $u,u' \in\cU$,
\whamrm{(i)} $\displaystyle \|  \barf(x,u) - \barf(x',u')  \|_\cX  \leq L_{\barf} [\|x-x' \|_\cX  + \| u-u'\|_\cU]$, in which $L_{\barf} = L_f \max\{1,L_\nu\}$.

\whamrm{(ii)}  $\displaystyle \|  \barF(x) - \barF(x')  \|_\cX \leq L_{\barF} \|x-x' \|_\cX $, in which $L_{\barF} =L_{\barf} (1 + L_\nu L_u)$.

\whamrm{(iii)} $\displaystyle \|u^\star(x)-u^\star(x')\|_\cU\leq L_u\|x-x'\|_\cX$, in which $L_u=L_{G,x}/(1-\rho)$.
\qed
\end{lemma}

\subsection{Stability in the sense of ultimate boundedness}

The first main result presented concerns conditions under which the plant's state and the controller's tracking error are ultimately bounded in first moment.

Letting $m_k=\Expect[\|x_k\|_\cX]$ and $q_k=\Expect[\|u_k-u^\star(x_k)\|_\cU]$, the next theorem obtains a recursive inequality for the joint process $(m_k,q_k)^\transpose$.

\begin{theorem}
\label[theorem]{t:recur_total}
Suppose that (A1)--(A5) hold and that $\barF(0)=0$. Then, for every integer $n\geq1$, the joint process $(m_k,q_k)^\transpose$ satisfies
\begin{equation}
\begin{bmatrix}
m_k\\
q_k
\end{bmatrix}
\leq
\cA(n,T)
\begin{bmatrix}
m_{k-1}\\
q_{k-1}
\end{bmatrix}
+
\begin{bmatrix}
w_m(n,T)\\
w_q(n,T)
\end{bmatrix},
\label{e:moment_recur}
\end{equation}
where
\[
\cA(n,T)
=
\begin{bmatrix}
\cA_{11} & \cA_{12}\\
\cA_{21} & \cA_{22}
\end{bmatrix}
\]
with
\[
\begin{aligned}
\cA_{11}&=e^{-\zeta T}+\frac{L_{\barf}^2L_uL_{\barF}}{\zeta}
\left(e_T^{d1}+e_T^{d2}+e_T^{d3}+\frac{e_T^{d4}}{L_{\barf}}\right),\\
\cA_{12}&=L_fT e^{L_fT}L_\nu,\\
\cA_{21}&=\rho^nL_u(L_f+L_{\barf}L_u)T e^{L_fT},\\
\cA_{22}&=\rho^n\bigl(1+L_{\barf}L_uT e^{L_fT}\bigr).
\end{aligned}
\]
The quantities $e^{d1}_T,\ldots,e^{d4}_T$ are defined in \Cref{t:ed}, while $w_m(n,T)$ and $w_q(n,T)$ are given in \Cref{t:m_rec,t:q_rec}. In particular,
\[
w_m(n,T)\to0
\quad\text{as}\quad
(\sigma_v,\sigma_f)\to(0,0),
\]
and
\[
w_q(n,T)\to0
\quad\text{as}\quad
(\sigma_f,\sigma_G)\to(0,0).
\]
\end{theorem}

We note that the assumption the origin is the unique equilibrium for the reduced model is without loss of generality. Under the standing completeness and invariance conditions, Assumption (A4) gives a unique equilibrium for the RM, which we choose to be the origin. Indeed, if the equilibrium associated with the RM is $\xRMocp \neq 0$, one could consider the ODE $\dottilxRM = \barF(\tilxRM+\xRMocp )$ in which $\tilxRM = \xRM -\xRMocp $, or equivalently, obtain bounds on deviation of the plant's state by re-defining $m_k = \Expect[\| x_k - \xRMocp  \|_\cX]$.

In view of \eqref{e:moment_recur}, ultimate boundedness of the joint first-moment sequence can be established, as shown by the next two results, provided the matrix $\cA(n,T)$ is Schur. We first establish ultimate boundedness of the joint-process sampled at each of the zero order hold times $kT$, followed by a continuous-time extension of this result valid for all $t \in \real$.

\begin{corollary}
\label[corollary]{t:Moment_ball}
Suppose the assumptions of \Cref{t:recur_total} hold. Fix any integer $n\geq1$ and any $T>0$ such that $\cA(n,T)$ is Schur. Then the following upper bound holds for all $x_0\in\cX$, $u_0\in\cU$:
\[
\limsup_{k \to \infty}\begin{bmatrix}
m_k
\\
q_k
\end{bmatrix} 
\leq 
\begin{bmatrix}
\overline{m}
\\
\overline{q}
\end{bmatrix} 
\]
where
\[
\begin{bmatrix}\overline m\\\overline q\end{bmatrix}
=(I-\cA(n,T))^{-1}
\begin{bmatrix}w_m(n,T)\\w_q(n,T)\end{bmatrix}.
\]
In particular, $\overline m,\overline q\to0$ as $(\sigma_v,\sigma_f,\sigma_G)\to(0,0,0)$.
\end{corollary}

Let $u(t):=u_k$ for $t\in[kT,(k+1)T)$ and
$
\cE(t):=\Expect\!\left[\|x(t)\|_\cX
+\|u(t)-u^\star(0)\|_\cU\right]
$.

% Let
% $
% \cE(t):=\Expect\!\left[\|x(t)\|_\cX
% +\|u(t)-u^\star(0)\|_\cU\right]
% $.

\begin{theorem}
\label[theorem]{t:all_time_first_moment}
Suppose the assumptions of \Cref{t:recur_total} hold. Moreover, fix an integer $n\geq1$ and $T>0$ such that $\cA(n,T)$ is Schur. 
Then, there exist constants $C\geq1$ and $\lambda>0$, independent of the initial condition $\cE(0)$, such that, for every $x_0\in\cX$ and $u_0\in\cU$,
\begin{equation}
\mathcal E(t)\leq C e^{-\lambda t}\mathcal E(0)+R(n,T),
\qquad t\geq0.
\label{eq:all_time_first_moment}
\end{equation}
where $R(n,T):=(1+L_u)\overline m+\overline q
+T e^{L_fT}\bigl[\sigma_f+(L_f+L_{\bar f}L_u)\overline m+L_{\bar f}\overline q\bigr]$ and $\overline{m},\overline{q}$ are defined in \Cref{t:Moment_ball}.

%\[
%\begin{bmatrix}\overline m\\\overline q\end{bmatrix}
%:=(I-\cA(n,T))^{-1}
%\begin{bmatrix}w_m(n,T)\\w_q(n,T)\end{bmatrix},
%\]
In particular, $\limsup_{t\to\infty}\mathcal E(t)\leq R(n,T)$ and
$
R(n,T)\longrightarrow0
\quad\text{as}\quad(\sigma_v,\sigma_f,\sigma_G)\longrightarrow(0,0,0)$.

If, in addition, $\sigma_v=\sigma_f=\sigma_G=0$, then $R(n,T)=0$, yielding $(0,u^\star(0))$ an exponentially stable equilibrium in first moment on the domain $\cX\times\cU$.
\end{theorem}

As discussed following the introduction of our assumptions, the deterministic setting studied in \cite{v8ChenBulloDallAnese2026} is recovered as a special case of our framework when $\sigma_v=\sigma_f=\sigma_G=0$.

% \medskip
% \noindent\textit{Remark.}
% The stochastic-oracle variance enters only through the additive term $w_q(n,T)$. The matrix $\cA(n,T)$ depends on the stochastic algorithm through the contraction factor $\rho$ of its mean map. Increasing $n$ reduces the term $\rho^n$ in $\cA_{22}$, but does not remove the state variation that occurs during the physical sampling interval; this is why the terms proportional to $T\text{e}^{L_fT}$ in $\cA_{21}$ and $\cA_{22}$ are not multiplied by $\rho^n$.
% \medskip

% For the Schur condition, define
% \begin{equation}\label{eq:schur_constants}
% \begin{aligned}
%     C_1&:=L_{\barf}L_uL_{\barF},\\
%     C_2&:=\max\{4L_f+2\zeta,\,2L_{\barf}\},\\
%     a&:=L_{\barf}L_u,\\
%     K&:=L_uL_fL_\nu(L_f+L_{\barf}L_u),\\
%     \delta_n&:=1-\rho^n,
% \end{aligned}
% \end{equation}
% and
% \begin{equation}\label{eq:Bn_Hn}
%     B_n
%     :=
%     a+\frac{C_1}{\zeta}\delta_n+\frac{K}{\zeta},
%     \qquad
%     H_n
%     :=
%     \frac{2\delta_n}{
%     B_n+
%     \sqrt{
%     B_n^2-\frac{4C_1a}{\zeta}\delta_n
%     }}.
% \end{equation}
% The expression under the square root is nonnegative because
% \[
% B_n^2-\frac{4C_1a}{\zeta}\delta_n
% =
% \left(a-\frac{C_1}{\zeta}\delta_n\right)^2
% +
% \frac{2K}{\zeta}
% \left(a+\frac{C_1}{\zeta}\delta_n\right)
% +
% \frac{K^2}{\zeta^2}.
% \]

Next we establish, for every fixed iteration count $n$, the existence of a threshold $\widehat T(n)>0$ such that the Schurness condition on $\cA(n,T)$ holds for every sampling interval $T\in(0,\widehat T(n))$. Then, under an additional condition on $n$, we obtain a closed-form expression $T(n)$ for such a threshold. Let $\overline{p}_n = \rho^n (1+ \zeta/L_{\barF})$, $C_1:=L_\barf L_u L_{\barF} = L_{\barf}^2 L_u(1+L_\nu L_u)$ and $C_2:=\max\{4L_f+2\zeta, 2 L_\barf\}$.

\begin{lemma}
\label[lemma]{t:A_small_T}
Suppose that (A1)--(A5) hold and that $\barF(0)=0$. For every fixed integer $n\geq1$, there exists $\widehat T(n)>0$ such that $\cA(n,T)$ in \Cref{t:recur_total} is Schur for every $0<T<\widehat T(n)$.
\end{lemma}

%\blue{A proof based on the small-$T$ expansion of the comparison matrix is given in the technical proofs. The additional restriction in the next lemma is needed only for its particular closed-form certificate.}

%\wham{Cite note after def. 3.2 from BUllo}

\begin{lemma}
\label[lemma]{t:A_is_schur}
Suppose that (A1)--(A5) hold and that $\barF(0)=0$. Fix an integer $n\geq1$ such that either $L_u=0$, or $L_u>0$ and $\overline p_n<1$. Then $\cA(n,T)$ in \Cref{t:recur_total} is Schur for every $0<T<T(n)$, where
\begin{equation}
T(n)=\begin{cases}
+\infty,&L_u=0,\\[1mm]
\displaystyle\frac1{C_2}\log\left(1+\frac{\zeta C_2}{C_1+D(n)}\right),
&L_u>0,\ \overline p_n<1, 
\end{cases}
\label{e:T_upp}
\end{equation}
where
\[
D(n)=\frac{\rho^n L_uL_fL_\nu(L_f+L_{\barf}L_u)}{1-\overline p_n}.
\]
If $L_u>0$, then
\[
\lim_{n\to\infty}T(n)=\frac1{C_2}\log\left(1+\frac{\zeta C_2}{C_1}\right).
\]
If $L_u=0$, $\cA(n,T)$ is upper triangular with diagonal entries $e^{-\zeta T}$ and $\rho^n$, so no upper restriction on $T$ is required.
\end{lemma}

% \begin{lemma}
% \label[lemma]{t:A_is_schur}
% Suppose that (A1)--(A5) hold, $\barF(0)=0$, and $n\geq1$. Then the matrix $\cA(n,T)$ in \Cref{t:recur_total} is Schur for every
% \begin{equation}\label{e:T_upp}
%     0<T<T(n),
%     \qquad
%     T(n):=
%     \frac{1}{C_2}
%     \log\!\left(1+C_2H_n\right).
% \end{equation}
% Moreover, since $\delta_n\to1$ as $n\to\infty$,
% \[
% \lim_{n\to\infty}T(n)
% =
% \frac{1}{C_2}\log(1+C_2H_\infty),
% \]
% where
% \[
% B_\infty
% =
% a+\frac{C_1}{\zeta}+\frac{K}{\zeta},
% \qquad
% H_\infty
% =
% \frac{2}{
% B_\infty+
% \sqrt{
% B_\infty^2-\frac{4C_1a}{\zeta}
% }}.
% \]
% \end{lemma}

The special case $L_u=0$ is degenerate. The fixed point $u^\star$ associated with the DT system is independent of the plant's state, and since the mean algorithmic map is a contraction, the algorithm converges to a neighborhood of $u^\star$ with size dictated by $\sigma_G$, regardless of the sampled state.
Thus, since the RM is contracting, the interconnection is ultimately bounded irrespective of the sampling period.

For $L_u>0$, the condition $\overline{p}_n<1$ in \Cref{t:A_is_schur} allows us to obtain a closed-form expression for $T(n)$. This condition is not as restrictive as it might seem at first glance since $\zeta/L_{\barF} \leq 1$ always holds. The Cauchy-Schwarz inequality for weak-pairings (see the note after \cite[Def. 3.2]{FB:26-CTDS}) gives $|\osLip_x(\barF)| \leq \Lip_x(\barF)$, which implies
$\zeta \leq -\osLip_x(\barF) \leq \Lip_x(\barF)$, while $\Lip_x(\barF) \leq L_{\barF}$  holds trivially as $\Lip_x(\barF)$ is the minimal Lipschitz constant for $\barF$.
Moreover, the bound  $\zeta/L_{\barF} \leq 1$ also gives $\overline{p}_n \leq 2 \rho^n$, meaning that a sufficient condition for $\overline{p}_n<1$ to be satisfied is $\rho^n < 1/2$.

Combining the representation in \Cref{t:recur_total} with the Schur stability of $\cA(n,T)$ established in \Cref{t:A_small_T,t:A_is_schur}, we obtain the ultimate boundedness results in \Cref{t:Moment_ball,t:all_time_first_moment}, which hold for sufficiently small $T$ at every fixed $n$. Having established ultimate boundedness of the state and algorithm error trajectories, we then bound the deviation between the state of the CT--DT interconnection and the trajectory of the reduced model.

%\rd{Repetitive} \blue{In this case, \Cref{t:A_small_T,t:Moment_ball} recover convergence of the plant state and controller tracking error for every fixed $n\geq1$ and sufficiently small $T$, consistently with \cite[Thm. 3.6]{v8ChenBulloDallAnese2026}.}

%\subsection{Coupling with the reduced model}

\begin{corollary}
\label[corollary]{t:Incr_stab}
Suppose the assumptions of \Cref{t:Moment_ball} hold. For arbitrary initial conditions $x_0,\xRM_0\in\cX$ and $u_0\in\cU$,
\[
\limsup_{k\to\infty}\Expect[\|x_k-\xRM(kT)\|_\cX]
=\limsup_{k\to\infty}m_k\leq\overline m.
\]
% Equivalently, the bound can be written as $b^\circ/(1-e^{-\zeta T})$, where
% \[
% b^\circ:=(1-e^{-\zeta T})\overline m\longrightarrow0
% \quad\text{as}\quad(\sigma_v,\sigma_f,\sigma_G)\to(0,0,0).
% \]
\end{corollary}

%This corollary follows from the ultimate boundedness and convergence of the contractivity of the reduced model. It gives the same asymptotic plant-state bound as \Cref{t:Moment_ball}. 

\subsection{Extensions to Stability in Second Moment}
The first-moment analysis above is deliberately chosen because it applies directly to the shared-sample interconnection and does not require independence between the physical responses and the stochastic perturbation of the mean map  $\Delta$. For the second-moment plant bounds below, we additionally require the state norm to be induced by an inner product:
\begin{equation}
\|x\|_\cX=\sqrt{x^\transpose P x},\qquad P=P^\transpose\succ0.
\label{eq:second_moment_inner_product}
\end{equation}
All state-norm constants and the contraction assumption (A4) must hold in this same norm as this permits the conditional mean-zero plant error to cancel in the squared-norm expansion. The controller norm $\|\cdot\|_\cU$ may remain arbitrary: its estimates use the triangle inequality and Peter-Paul's inequality without an inner-product expansion.

Letting $m^{(2)}_k=\Expect[\|x_k\|^2_\cX]$ and $q^{(2)}_k=\Expect[\|u_k-u^\star(x_k)\|^2_\cU]$, the next theorem is the second-moment counterpart of \Cref{t:recur_total}.

\begin{theorem}
\label[theorem]{t:recur_total_2}
Suppose that (A1)--(A5) hold and that $\barF(0)=0$, with the state norm satisfying \eqref{eq:second_moment_inner_product}. Then, for every integer $n\geq1$, the joint process $(m^{(2)}_k,q^{(2)}_k)^\transpose$ satisfies
\begin{equation}
\begin{bmatrix}
m^{(2)}_k\\
q^{(2)}_k
\end{bmatrix}
\leq
\cA^{(2)}(n,T)
\begin{bmatrix}
m^{(2)}_{k-1}\\
q^{(2)}_{k-1}
\end{bmatrix}
+
\begin{bmatrix}
w^{(2)}_m(n,T)\\
w^{(2)}_q(n,T)
\end{bmatrix},
\label{e:moment_recur_2}
\end{equation}
where
\[
\cA^{(2)}(n,T)
=
\begin{bmatrix}
\cA^{(2)}_{11} & \cA^{(2)}_{12}\\
\cA^{(2)}_{21} & \cA^{(2)}_{22}
\end{bmatrix}
\]
with
\[
\begin{aligned}
\cA_{11}^{(2)}&=e^{-\zeta T}+\frac{3}{1-e^{-\zeta T}}
\left[\frac{L_{\barf}^2L_uL_{\barF}}{\zeta}
\left(e_T^{d1}+e_T^{d2}+e_T^{d3}+\frac{e_T^{d4}}{L_{\barf}}\right)\right]^2,\\
\cA_{12}^{(2)}&=\frac{3L_f^2T^2 e^{2L_fT}L_\nu^2}{1-e^{-\zeta T}},\\
\cA_{21}^{(2)}&=\frac{3\rho^{3n/2}}{1-\rho^{n/2}}
L_u^2T^2(L_f+L_{\barf}L_u)^2e^{2L_fT},\\
\cA_{22}^{(2)}&=\rho^n\Big(1+\frac{3\rho^{n/2}}{1-\rho^{n/2}}
T^2L_u^2L_{\barf}^2e^{2L_fT}\Big).
% \cA_{21}^{(2)}&=\frac{3\rho^{3n/2}{1-\rho^{n/2}}}
% L_u^2T^2(L_f+L_{\barf}L_u)^2e^{2L_fT},\\
% \cA_{22}^{(2)}&=\rho^n\left(1+\frac{3\rho^{n/2}{1-\rho^{n/2}}}
% T^2L_u^2L_{\barf}^2e^{2L_fT}\right).
\end{aligned}
\]
The quantities $e^{d1}_T,\ldots,e^{d4}_T$ are defined in \Cref{t:ed}, while $w_m^{(2)}(n,T)$ and $w_q^{(2)}(n,T)$ are given in \Cref{t:m2_rec,t:q2_rec}. In particular,
\[
w^{(2)}_m(n,T)\to0
\quad\text{as}\quad
(\sigma_v,\sigma_f)\to(0,0),
\]
and
\[
w^{(2)}_q(n,T)\to0
\quad\text{as}\quad
(\sigma_f,\sigma_G)\to(0,0).
\]
\end{theorem}

Ultimate boundedness in second moment then follows from \eqref{e:moment_recur_2} whenever $\cA^{(2)}(n,T)$ is Schur.

\begin{corollary}
\label[corollary]{t:Moment_ball_2}
Suppose the assumptions of \Cref{t:recur_total_2} hold. Fix any integer $n\geq1$ and any $T>0$ such that $\cA^{(2)}(n,T)$ is Schur, as stated by the next result.
%Such a $T$ exists for every fixed $n$ by \Cref{t:A_small_T_2}, and \Cref{t:A_is_schur_2} gives an explicit sufficient certificate under its additional condition. 
Then the following upper bound holds:
\[
\limsup_{k \to \infty}\begin{bmatrix}
m^{(2)}_k
\\
q^{(2)}_k
\end{bmatrix} 
\leq 
\begin{bmatrix}
\overline{m}^{(2)}
\\
\overline{q}^{(2)}
\end{bmatrix} 
\]
where
\[
\begin{bmatrix}\overline m^{(2)}\\\overline q^{(2)}\end{bmatrix}
=(I-\cA^{(2)}(n,T))^{-1}
\begin{bmatrix}w_m^{(2)}(n,T)\\w_q^{(2)}(n,T)\end{bmatrix}.
\]
In particular, $\overline m^{(2)},\overline q^{(2)}\to0$ as $(\sigma_v,\sigma_f,\sigma_G)\to(0,0,0)$.
\end{corollary}

As in the first-moment case, $\cA^{(2)}(n,T)$ is Schur for every fixed $n$ and sufficiently small $T$, and a closed-form threshold is established under an additional condition on $n$. Let $\overline{p}^{(2)}_n = \rho^n \Big( 1+\frac{\zeta^2 \rho^{n/2}}{(1-\rho^{n/2}) L_{\barF}^2} \Big)$.

\begin{lemma}
\label[lemma]{t:A_small_T_2}
Suppose the assumptions of \Cref{t:recur_total_2} hold. For every fixed integer $n\geq1$, there exists $\widehat T^{(2)}(n)>0$ such that $\cA^{(2)}(n,T)$ is Schur for every $0<T<\widehat T^{(2)}(n)$.
\end{lemma}

\begin{lemma}
\label[lemma]{t:A_is_schur_2}
Suppose the assumptions of \Cref{t:recur_total_2} hold. Fix an integer $n\geq1$ such that either $L_u=0$, or $L_u>0$ and $\overline p_n^{(2)}<1$. Then $\cA^{(2)}(n,T)$ is Schur for every $0<T<T^{(2)}(n)$, where
\begin{equation}
T^{(2)}(n)=\begin{cases}
+\infty,&L_u=0,\\[1mm]
\displaystyle\frac1{C_2}\log\left(1+\frac{\zeta C_2}{\sqrt{3C_1^2+D^{(2)}(n)}}\right),
&L_u>0,\ \overline p_n^{(2)}<1.
\end{cases}
\label{e:T_upp_2}
\end{equation}
For the second branch,
\[
D^{(2)}(n)=\frac{9\rho^{3n/2}L_u^2L_f^2L_\nu^2(L_f+L_{\barf}L_u)^2}
{(1-\rho^{n/2})(1-\overline p_n^{(2)})}.
\]
If $L_u>0$, then
\[
\lim_{n\to\infty}T^{(2)}(n)=\frac1{C_2}\log\left(1+\frac{\zeta C_2}{\sqrt3 C_1}\right).
\]
If $L_u=0$, $\cA^{(2)}(n,T)$ is upper triangular with diagonal entries $e^{-\zeta T}$ and $\rho^n$.
\end{lemma}

Finally, the second-moment bound also holds for the deviation between the state of the CT--DT interconnection and the trajectory of the RM.

\begin{corollary}
\label[corollary]{t:Incr_stab_2}
Suppose the assumptions of \Cref{t:Moment_ball_2} hold. For arbitrary initial conditions $x_0,\xRM_0\in\cX$ and $u_0\in\cU$,
\[
\limsup_{k\to\infty}\Expect[\|x_k-\xRM(kT)\|_\cX^2]
=\limsup_{k\to\infty}m_k^{(2)}\leq\overline m^{(2)}.
\]
% Equivalently, the bound is $b^\bullet/(1-e^{-\zeta T})$, where
% \[
% b^\bullet:=(1-e^{-\zeta T})\overline m^{(2)}\longrightarrow0
% \quad\text{as}\quad(\sigma_v,\sigma_f,\sigma_G)\to(0,0,0).
% \]
\end{corollary}

%Bounded second moments and convergence of $\xRM(kT)$ to zero yield the equality of the two limit superiors.

%\clearpage

\section{Numerical Experiments}
In this section, we survey numerical results from two distinct examples: (i) a simple, scalar-valued  problem designed to illustrate the theoretical contributions presented in \Cref{s:main}; and (ii) the recurring example of the highway corridor that was re-visited throughout the paper.

\label{s:exp}
\subsection{Scalar example}

\begin{table}[t]
\centering
\small
\begin{tabular}{lccccccccl}
\toprule
Experiment & $\omega$ & $\alpha$ & $\beta$ & $r$
    & $\alpha\beta$  & PO stabilizes? & PS stabilizes? & Open-loop stable? \\
\midrule
1 & $-0.5$  & $0.8$  & $0.8$ & $1.0$ & $0.64$ & yes & yes & yes \\
2 & $0.3$  & $-1.0$ & $1.0$ & $0.5$ & $-1.0$  & yes & yes & no \\
3 & $0.25$ & $-0.4$ & $1.0$ & $0.5$ & $-0.4$  & \textbf{no} & yes & no \\
4 & $-0.5$  & $0.8$  & $1.0$ & $0.5$ & $0.8$  & yes & \textbf{no} & yes \\
\bottomrule
\end{tabular}
\caption{Parameter choices for experiments 1 through 4.}
\label{tab:params}
\end{table}

\begin{table}[t]
\centering
\small
\begin{tabular}{lccccccc}
\toprule
 & \multicolumn{7}{c}{$T(n)$} \\
\cmidrule(lr){2-8}
 & $n=1$ & $n=3$ & $n=5$ & $n=10$ & $n=20$ & $n=30$ & $n\to\infty$ \\
\midrule
Exp 1 (PO) & 0.08187 & 0.22788 & 0.27014 & 0.29955 & 0.30632 & 0.30664 & 0.30666 \\
Exp 1 (PS) & 0.02648 & 0.08922 & 0.11950 & 0.15007 & 0.16296 & 0.16462 & 0.16488 \\
Exp 2 (PO) & 0.02628 & 0.09643 & 0.12993 & 0.16264 & 0.17500 & 0.17627 & 0.17642 \\
Exp 2 (PS) & N/A & 0.07891 & 0.12347 & 0.17043 & 0.19366 & 0.19777 & 0.19875 \\
Exp 3 (PS) & 0.00683 & 0.01811 & 0.02591 & 0.03674 & 0.04339 & 0.04468 & 0.04499 \\
Exp 4 (PO) & 0.02562 & 0.07170 & 0.09627 & 0.12193 & 0.13206 & 0.13311 & 0.13324 \\
\bottomrule
\end{tabular}
\caption{Values of $T(n)$ from \Cref{t:A_is_schur} for the scalar experiments, truncated downward to five decimal places.}
\label{tab:Tcrit}
\end{table}

\begin{table}[t]
\centering
\small
\begin{tabular}{lccccccc}
\toprule
 & \multicolumn{7}{c}{$T^{(2)}(n)$} \\
\cmidrule(lr){2-8}
 & $n=1$ & $n=3$ & $n=5$ & $n=10$ & $n=20$ & $n=30$ & $n\to\infty$ \\
\midrule
Exp 1 (PO) & 0.03050 & 0.14253 & 0.19302 & 0.22007 & 0.22220 & 0.22222 & 0.22222 \\
Exp 1 (PS) & 0.00983 & 0.04199 & 0.06851 & 0.10080 & 0.10837 & 0.10864 & 0.10866 \\
Exp 2 (PO) & 0.00941 & 0.04557 & 0.07523 & 0.11029 & 0.11736 & 0.11755 & 0.11755 \\
Exp 2 (PS) & N/A & 0.03504 & 0.06542 & 0.11392 & 0.13434 & 0.13569 & 0.13580 \\
Exp 3 (PS) & 0.00198 & 0.00656 & 0.01157 & 0.02164 & 0.02659 & 0.02693 & 0.02696 \\
Exp 4 (PO) & 0.00908 & 0.03205 & 0.05341 & 0.07999 & 0.08551 & 0.08565 & 0.08566 \\
\bottomrule
\end{tabular}
\caption{Values of $T^{(2)}(n)$ from \Cref{t:A_is_schur_2} for the scalar experiments, truncated downward to five decimal places.}
\label{tab:Tcrit2}
\end{table}

\begin{figure}[t]
    \centering
    \includegraphics[width=\textwidth]{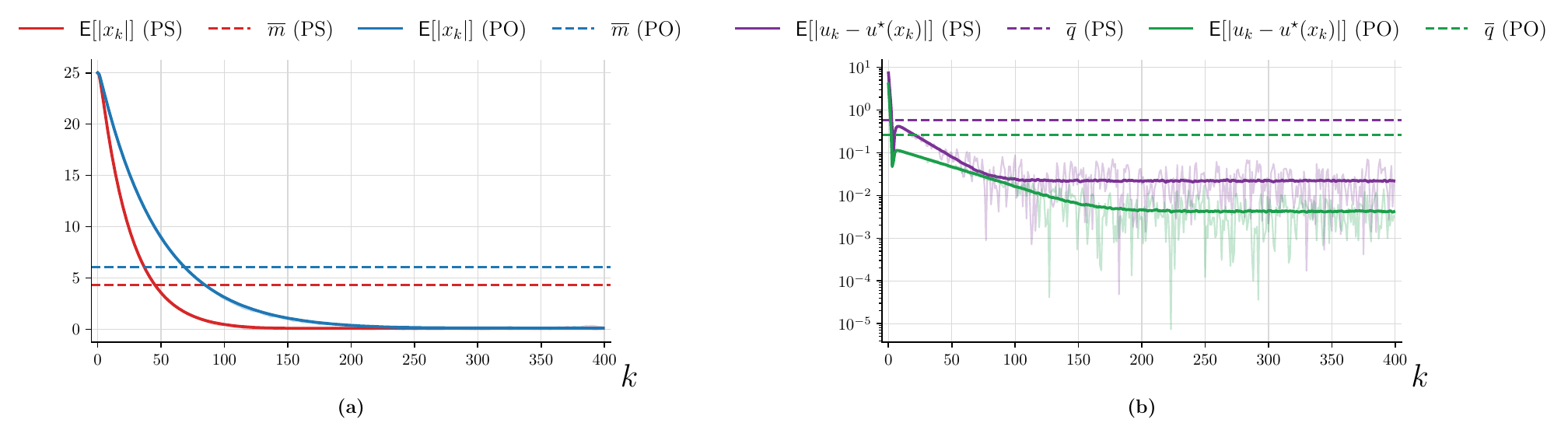}
    \caption{Evolution of the CT plant state and the algorithmic tracking error for experiment 2. 
Translucent curves represent a single realization, while solid curves represent Monte Carlo estimates of the expectation over $10^3$ independent runs.}
 \label{fig:experiment2a}
\end{figure}

\begin{figure}[t]
    \centering  \includegraphics[width=\textwidth]{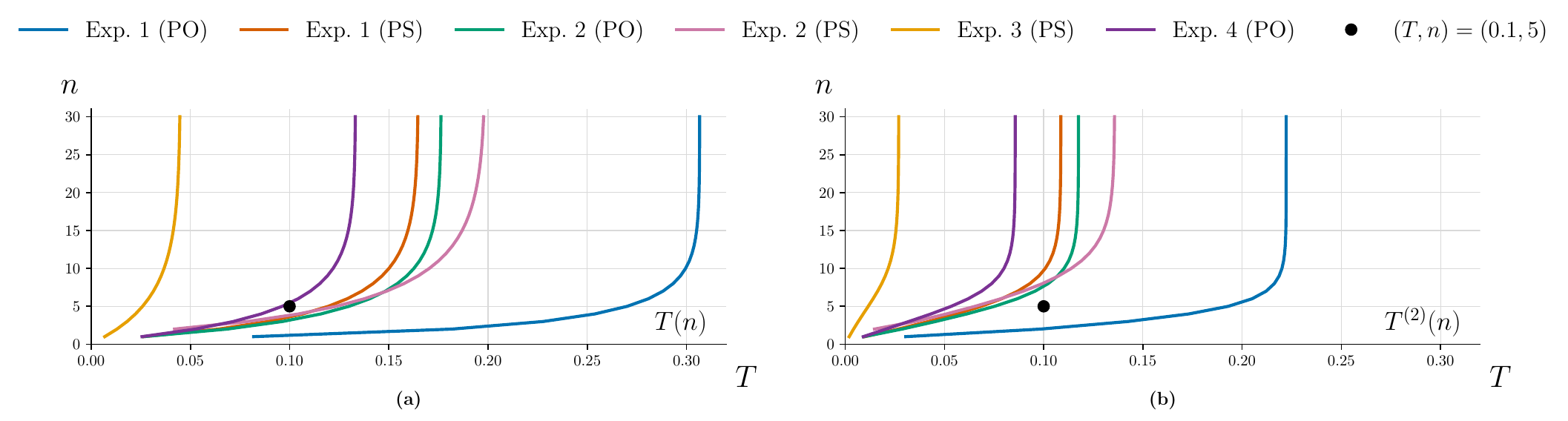}
\caption{Stability region boundaries for all experiments: (a) first moment, $T(n)$ from \Cref{t:A_is_schur}; (b) second moment, $T^{(2)}(n)$ from \Cref{t:A_is_schur_2}.}
\label{fig:stability_region}
\end{figure}

We consider a general scalar-valued CT system of the form
\begin{equation}
  \dot{x} = f(x,v) = \omega\,x + v
  \label{eq:exp_plant}
\end{equation}
in which $\omega \in \real$, $\cX=\cU=\cV=\real$, and $r>0$. The plant is open-loop unstable if $\omega>0$.
 
In this example, we assume that the 
decision-dependent randomness satisfies the location-scale family model:  $v\overset{d}{=}\beta u+\varepsilon$ with $\beta>0$, $\Expect[\varepsilon]=0$,
$\Var(\varepsilon)=\sigma^2$. This implies that the induced mean response is
$m(u)=\Expect_{v\sim\cD(u)}[v]=\beta u$.

The stochastic optimization criterion of interest is
\[
J(x,u) = \Expect_{v\sim \cD(u)}
\!\left[\ell(x,u,v)\right] \, , \qquad  \ell(x,u,v) = \tfrac{1}{2}\,(u-\alpha x)^2 + r\,u\,v .\label{eq:exp_ell}
\]
We consider two notions of algorithmic equilibrium.
\wham{$\bullet$} \textbf{Performatively Optimal Equilibrium:} The equations below use the population-model parameter $\beta$. They describe the true performative objective when $\beta$ is known; substituting an estimate instead targets the corresponding approximate-model objective. The performatively optimal equilibrium is defined as
\[
u^{\mathrm{PO}}(x) \in \arg\min_{u \in \cU}  \, \Expect_{v\sim \cD(u)}
\!\left[\ell(x,u,v)\right]
\]

Taking the expectation over $v\sim\cD(u)$ and using $\Expect[v]=\beta u$, we obtain the closed-form objective
\begin{equation}
  J(x,u) 
         = \tfrac{1}{2}\,(u-\alpha x)^2 + r\beta\,u^2 .
          \label{eq:exp_J}
\end{equation}
Its corresponding deterministic gradient descent algorithm is 
\begin{equation}
\widehat{\sfG}_{\mathrm{PO}}(x,u,v)
    =\sfG_{\mathrm{PO}}(x,u)
    =u-\eta\bigl[(1+2r\beta)u-\alpha x\bigr]
\end{equation}
in which $\eta>0$ is the step-size.
The above map does not use the physical (or simulated) response $v$. Its $n$ inner updates use the fixed sampled state $x_k$ and the initialization $u_{k-1,0}=u_{k-1}$, as in \eqref{eq:ctdt_interconnection}.
 
 Moreover, its fixed point is
$u^\star(x) = u^{\mathrm{PO}}(x) = \frac{\alpha}{1+2r\beta} x$, with associated reduced model:
\[
\dot{x} = \barF(x) = \left(\omega + \frac{\alpha\beta}{1+2r\beta}\right)x 
\]

\wham{$\bullet$} \textbf{Performatively Stable Equilibrium:} This notion holds the response distribution fixed while optimizing, and requires the resulting decision to induce that same distribution:
\[
u^{\mathrm{PS}}(x) \in \arg\min_{u \in \cU} \,\Expect_{v\sim \cD(u^{\mathrm{PS}}(x))}
\!\left[\ell(x,u,v)\right]
\]

The stochastic gradient descent algorithm and its mean map are
\begin{equation}
\begin{aligned}
    \widehat{\sfG}_{\mathrm{PS}}(x,u,v)
        &=u-\eta\bigl[u-\alpha x+rv\bigr],\\
    \sfG_{\mathrm{PS}}(x,u)
        &=u-\eta\bigl[(1+r\beta)u-\alpha x\bigr].
\end{aligned}
\end{equation}
In the simulation-based implementation, the first update within the sampling interval $[kT,(k+1)T)$ uses the sampled state $x_k$ and the physical response of the previous interval $w_{k-1,0}=v_{k-1}$; any subsequent updates use simulated response draws at the intermediate decisions, with $x_k$ held fixed. In particular, the first reused sample need not be independent of $x_k$. The fixed point of the mean map is
$u^\star(x) = u^{\mathrm{PS}}(x) = \frac{\alpha}{1+r\beta} x$, with the corresponding reduced model:
\[
\dot{x} = \barF(x) = \left(\omega + \frac{\alpha\beta}{1+r\beta}\right)x 
\]

An interesting conclusion can be drawn from the above discussion: seeking a performatively optimal equilibrium does not necessarily imply more robustness for the CT system. This highly depends on the properties of the specific problem of interest. For example, we note that if $\alpha \beta<0$ then seeking a performatively stable equilibrium would result in a RM more
prone to stability when compared to performatively optimal equilibrium. The opposite behavior arises when $\alpha \beta>0$.

\wham{Results:} 
All of the experiments for which results are described next used $\sigma=0.3$, $T=0.1$, $n=5$, $\eta=0.1$,
$x_0=25$, $u_0=0$, and $N \in \{400, 10^3\}$ sampling periods.

Four experiments were designed using different choices for $\omega$, $\alpha$, $\beta$ and $r$. A detailed description of all of these parameter choices 
is given by \Cref{tab:params}.
The stabilizing sampling times associated with first- and second-moment ultimate boundedness from \Cref{t:A_is_schur,t:A_is_schur_2} are computed in \Cref{tab:Tcrit,tab:Tcrit2}. To specify their constants, let $a=1+2r\beta$ for PO and $a=1+r\beta$ for PS. For the parameters in \Cref{tab:params}, $0<\eta a<1$, and we use
\[
\begin{gathered}
L_f=\max\{|\omega|,1\}=1,\qquad L_\nu=\beta,\qquad
\rho=1-\eta a,\qquad L_{G,x}=\eta|\alpha|,\\
L_u=\frac{|\alpha|}{a},\qquad
L_{\bar f}=L_f\max\{1,\beta\},\qquad
L_{\bar F}=L_{\bar f}(1+\beta L_u),\qquad
\zeta=-\left(\omega+\frac{\alpha\beta}{a}\right).
\end{gathered}
\]

Only cases with $\zeta>0$ are tabulated. Positive entries are truncated downward to five decimal places; ``N/A'' denotes failure of the corresponding sufficient condition on $\overline p_n$ or $\overline p_n^{(2)}$.

 \begin{wrapfigure}[18]{r}{0.5\textwidth}
\vspace{-10pt}
  \centering
\includegraphics[width=0.48\textwidth]{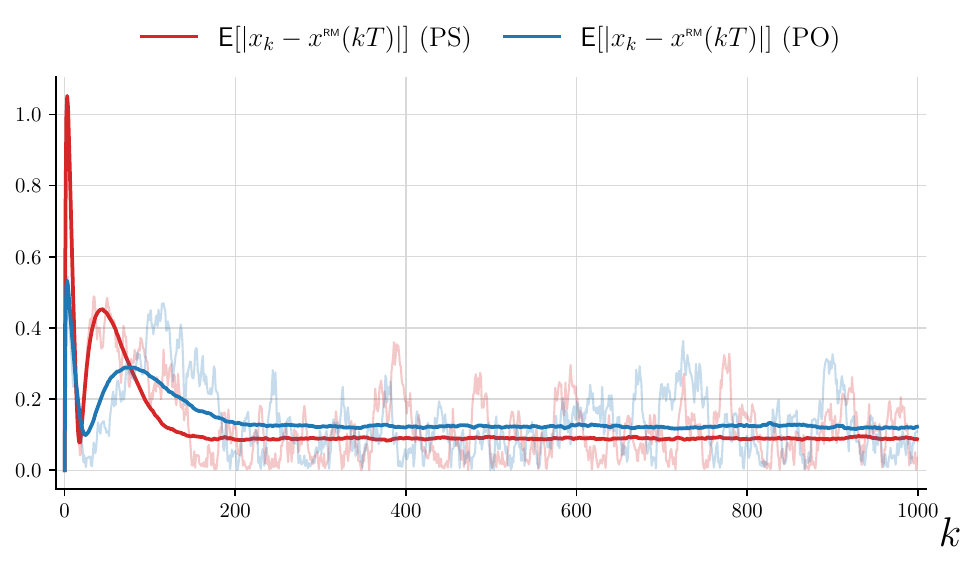}
  \caption{Deviation between the evolution of the CT plant state and the evolution of the RM state in $L_1$ norm for experiment 2. Translucent curves represent a single realization, while solid curves represent Monte Carlo estimates of the expectation over $10^3$ independent runs.}
  \label{fig:experiment2b}
\end{wrapfigure}

In view of the results in \Cref{t:A_is_schur}, tables detailing the sampling time $T(n)$ guarantees as functions of the number of iterations $n$
for first and second moment are given by \Cref{tab:Tcrit,tab:Tcrit2}, respectively. Additionally, a visual description of these stability regions can be found in \Cref{fig:stability_region}.
The evolution of the $L_1$ norm of the plant's state and the algorithmic tracking errors for Experiment 2 are shown in \Cref{fig:experiment2a} for $N=400$ sampling periods, while the deviation between the evolution of the CT system in this experiment and that of the associated reduced model is illustrated in \Cref{fig:experiment2b} for $N=10^3$. 

We see for this  problem that the sampling time guarantees for second moments are consistently more conservative than the first moment ones. Indeed, $T^{(2)}(n) \leq T(n)$ for all $n$ across all experiments.
Moreover, the plots obtained from this experiment agree with the theory developed in \Cref{s:main}: the sequences $\{m_k\}$ and $\{q_k\}$ converge to a bounded subset of the Euclidean space, and the deviation between the evolutions of the CT and RM systems remains bounded in the $L_1$ norm as $k \to \infty$.
The results obtained for the remaining experiments also agree with the theory in \Cref{s:main}, except in the cases where the PS/PO equilibria render the RM unstable (experiment 3 for PO and experiment 4 for PS), which is to be expected.

% \begin{figure}[t]
%     \centering
%     \includegraphics[width=\textwidth]{scalar_experiments_L3_fig2.png}
%     \caption{Results for experiments 3--4.
%     Translucent curves represent instantaneous values, while solid curves represent moving averages.}
%     \label{fig:experiments34}
% \end{figure}

\subsection{Running Example -- Highway Corridor}

\begin{table}[t]
\centering
\small
\begin{tabular}{lccccccc}
\toprule
 & \multicolumn{7}{c}{$T(n)$} \\
\cmidrule(lr){2-8}
 & $n=1$ & $n=3$ & $n=5$ & $n=10$ & $n=20$ & $n=30$ & $n\to\infty$ \\
\midrule
Highway corridor & 0.09709 & 0.11098 & 0.11260 & 0.11297 & 0.11298 & 0.11298 & 0.11298  \\
\bottomrule
\end{tabular}
\caption{Bound $T(n)$ from \Cref{t:A_is_schur} for the highway corridor, using the infinity-norm constants and truncating downward to five decimal places.}
\label{tab:traffic_Tn}
\end{table}

We now turn to the results of a simulation constructed upon the running example of the highway corridor.  Consider the location-scale model \eqref{e:v_loc_traffic}, written here as $v=-\beta u+\xi$ with $\|\xi\|_\infty\leq\delta$. Define the boxes $\cX=\{x:\|x\|_\infty\leq\bar x\}$ and $\cU=\{u:\|u\|_\infty\leq\bar u\}$. If $0<\eta<(r+s\beta)^{-1}$, each controller update has the form $u^+=(1-\eta(r+s\beta))u+\eta cx+\eta s\xi$. Consequently, we consider the following sufficient conditions: $\beta\bar u+\delta\leq\kappa\bar x, c\bar x+s\delta\leq(r+s\beta)\bar u.$ The CT condition follows from the boundary inequalities for the Metzler matrix $A$ with $\mu_\infty(A)=-\kappa$; the DT condition follows directly from the update above. 

For physical non-negativity, we let the nominal values for the number of vehicles, toll prices, and flows of the $i^\text{th}$ cell satisfy $N_i^* \geq \bar{x}$, $p_i^* \geq \bar{u}$, and $\lambda^*_i \geq \beta \bar{u} + \delta$.

\wham{Setup:}
We consider $m=3$ cells with parameters given as follows:
$a_i=1$, $\theta_1=\theta_2=0.8$, $\beta=0.2$, $\delta=5 \times 10^{-3}$, $r=1$, and
$c=s=\eta=0.5$. 
For each $k$, the entries of the vector $\xi_k$ were independently and identically sampled from a scaled and shifted uniform distribution with support on $[-\delta,\delta]$.
With $\bar{x}=0.1$ and $\bar{u} = 0.06$, we use the following nominal values: $N^*_i = 0.3$, $p^*_i = 1$ for each $i$, and $\lambda^* = (0.09,0.06,0.06)^\transpose$.

\begin{wrapfigure}[19]{r}{0.5\textwidth}
\vspace{-10pt}
  \centering
  \includegraphics[width=0.48\textwidth]{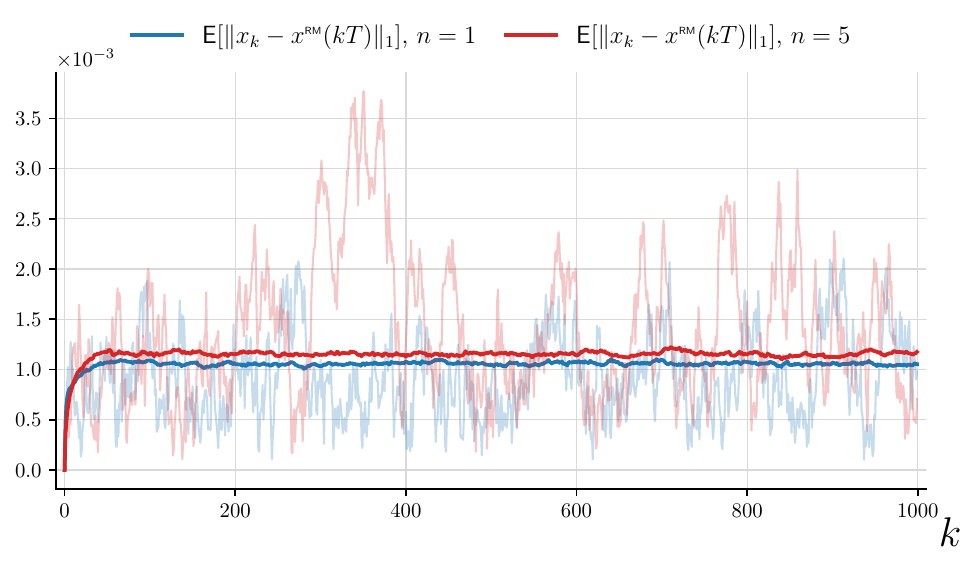}
  \caption{Deviation between the evolution of the CT plant state and the evolution of the RM state in $L_1$ norm for the highway corridor example. Translucent curves represent a single realization, while solid curves represent Monte Carlo estimates of the expectation over $10^3$ independent runs.}
  \label{fig:traffic_sim}
\end{wrapfigure}

The simulations carried out used $T=0.05$ with $N=10^3$ sampling periods. We initialized the CT-DT interconnection at $x_0=(0.08,0.06,0.05)^\top$ and  $u_0=0$ so that $\| x_0\|_\infty \leq \bar{x}$ and $\| u_0\|_\infty \leq \bar{u}$. We use the infinity norm for the plant, controller, and population spaces. The constants are:
$L_f=L_{\bar f}=\|A\|_\infty=1.8$, $L_\nu=0.2$, $\rho=0.45$, $L_{G,x}=0.25$,
$L_u=\frac{5}{11}$, $L_{\bar F}=\frac{108}{55}$, 
$\zeta=\kappa+\frac{\beta c}{r+s\beta}=\frac{16}{55}$,
$C_1=\frac{972}{605},\qquad C_2=\frac{428}{55}$.
Substituting these constants into \eqref{e:T_upp} gives \Cref{tab:traffic_Tn}.

\wham{Results:}
\Cref{fig:traffic_sim} depicts the deviation between the evolution of the CT system in the highway corridor example and its associated reduced model in $L_1$ norm. Moreover, the theoretical upper bound $T(n)$ for the sampling time obtained in \Cref{t:A_is_schur} is shown as a function of the number of iterations $n$ for this example in \Cref{tab:traffic_Tn}.

Similarly to what was observed in the toy example, the numerical results of the highway corridor example are in agreement with theory developed in \Cref{s:main}: the deviation between the evolutions of the CT and RM systems remains bounded in the $L_1$ norm as $k \to \infty$.

\clearpage
\section{Conclusions}
\label{s:Conc}

This paper studied the stability properties of an interconnection between a continuous-time plant and a discrete-time optimization algorithm in a stochastic setting with decision-dependent randomness. The two systems are interconnected through sampling and a zero-order hold. We formalized the notion of an idealized averaged system
for this interconnection known as the 
``reduced model'' (RM).
Under general conditions, we established the existence of, and a closed-form expression for, sufficiently small sampling intervals for which the interconnection is ultimately bounded in first and second moments. Finally, we showed that the state remains asymptotically within the same bound of the RM trajectory.

%\clearpage

\section*{Appendix}

\appendix

\section{Technical Proofs}
We use a filtration consistent with the unified chronology in \eqref{eq:ctdt_interconnection}. Let $\cF_k$ denote the information available at time $t_k=kT$ immediately before drawing the physical response $v_k$; in particular, $x_k$ and $u_k$ are $\cF_k$-measurable. Set
\[
    \mathcal H_{k,0}:=\cF_k.
\]
The first stochastic sample is the physical response,
\[
    w_{k,0}=v_k,
    \qquad
    v_k%\mid\cF_k
    \sim\cD(u_k).
\]
After this sample is observed, define
\[
    \mathcal H_{k,1}
    :=
    \mathcal H_{k,0}\vee\sigma(w_{k,0}).
\]
For $j=1,\ldots,n-1$, recursively define
\[
    \mathcal H_{k,j+1}
    :=
    \mathcal H_{k,j}\vee\sigma(w_{k,j}).
\]
Then $u_{k,j}$ is $\mathcal H_{k,j}$-measurable and, conditionally on $\mathcal H_{k,j}$,
\[
    w_{k,j}\sim\cD(u_{k,j}),
    \qquad j=0,\ldots,n-1.
\]
The plant state $x_{k+1}$ is generated from $(x_k,v_k)$, whereas $u_{k+1}=u_{k,n}$ is generated from the $n$ stochastic algorithmic updates. Thus $x_{k+1}$ and $u_{k+1}$ are generally dependent because they share the first random sample $w_{k,0}=v_k$. The first-moment analysis below does not require these two quantities to be independent. The sigma-algebra $\cF_{k+1}$ is taken to contain $\mathcal H_{k,n}$ and the resulting state $x_{k+1}$.

Moreover, observe that
\[
x_{k} = \phi_T(x_{k-1},v_{k-1})= x_{k-1} + \int_{0}^{T} f(x(s),v_{k-1}) \, ds\, , \quad v_{k-1} \sim \cD(u_{k-1})
\]
with $\barphi_T(x_{k-1},u_{k-1}) = \Expect_{v \sim \cD(u_{k-1})} [\phi_T(x_{k-1},v)]$.

Additionally, we consider the mean vector field $\barf(x,u) = \Expect_{v \sim \cD(u)} [f(x,v)]$ along with the solution to the \textit{reduced model} ODE $\dotxRM_t = \barF(\xRM_t)$ for $t>0$, in which $\barF(x) = \barf(x,u^\star(x))$ and let
\[
\psiF_T(x_{k-1},u)= x_{k-1} + \int_{0}^{T} \barf(\xPsi(s),u) \, ds
\]

\[
\psi_T(x_{k-1})= x_{k-1} + \int_{0}^{T} \barf(\xRS(s),u^\star(\xRS(s))) \, ds
\]
Here $\xPsi(s)$ denotes the solution of $\dot x=\barf(x,u)$ with $\xPsi(0)=x_{k-1}$, and
$\xRS(s)$ the solution of the reduced model with $\xRS(0)=x_{k-1}$, so that
$\psiF_T(x_{k-1},u)=\xPsi(T)$ and $\psi_T(x_{k-1})=\xRS(T)$.

\subsection{Coupled Description of the CT-DT Stochastic Interconnection}

We begin with the following definitions 
\begin{align}
e^a_k &= x_{k} - \barphi_T(x_{{k-1}}, u_{k-1})
\\
e^b_k &=\barphi_T(x_{{k-1}}, u_{k-1}) - \barphi_T(x_{{k-1}}, u^\star(x_{{k-1}}))
\\
e^c_k &=\barphi_T(x_{{k-1}}, u^\star(x_{{k-1}})) - \psiF_T(x_{{k-1}},u^\star(x_{{k-1}}))
\\
e^d_k &=\psiF_T(x_{{k-1}},u^\star(x_{{k-1}})) - \psi_T(x_{{k-1}})
\end{align}

The next two lemmas are from \cite[Sec. 4.9]{CSRL} and will be useful when bounding each one of the terms in our decomposition.

\begin{lemma}
\label[lemma]{t:BellmanG}
Let $\alpha$, $\beta$ and $z$ be non-negative functions defined on an interval $[0,T]$ with $T>0$. Assume that $\beta$ and $z$ are continuous and that the following inequality holds:
\[
z_t \leq \alpha_t + \int^t_0 \beta_s z_s \,  ds \quad 0 \leq t \leq T
\]
Then, 
\whamrm{(i)} The Gronwall inequality holds:
\[
z_t \leq \alpha_t + \int^t_0 \alpha_s \beta_s \text{e}^{\int^t_s \beta_r \, dr} \,  ds \quad 0 \leq t \leq T
\]

\whamrm{(ii)} If in addition $\alpha$ is non-decreasing, then
\[
z_t \leq \alpha_t \text{e}^{\int^t_0 \beta_s \, ds}  \quad 0 \leq t \leq T
\]
\qed
\end{lemma}

\begin{lemma}
\label[lemma]{t:growth_ODE}
Consider the ODE $\dot{x}_t = g(x_t)$ subject to the assumption that $g$ is globally uniformly Lipschitz continuous with constant $L_g$. Then, the following bound holds: there is a constant $B_g$ depending only on $g$ such that 
\[
\|  x_t - x_0  \|_\cX
\leq (B_g + L_g \| x_0 \|_\cX) t \text{e}^{L_g t} \, , \quad t \geq 0
\]
where $B_g = \| g(0)\|$.
\qed
\end{lemma}

The next lemma follows from \cite[Thm. 3.9~(i)]{FB:26-CTDS} and will aid us in getting bounds on the terms of our decomposition.
\begin{lemma}
\label[lemma]{t:Contraction}
Under (A4), it follows that for any $x,x' \in \cX$ and a fixed $T>0$,
\whamrm{(i)}$\displaystyle \| \psi_T(x) - \psi_T(x') \|_\cX \leq \text{e}^{-\zeta T} \|x -x'\|_\cX $

\whamrm{(ii)} If in addition, $\bar F(0)=0$, $\displaystyle \| \psi_T(x) \|_\cX  \leq \text{e}^{-\zeta T} \|x \|_\cX $
\qed
\end{lemma}

\begin{lemma}
\label[lemma]{t:Lip_flow}
Under (A1), the following inequality holds for the flow $\phi$: for a fixed $T>0$, all $v,v'\in\cV$ and all $x\in\cX$, under the standing flow-invariance conditions,
 \[ 
 \| \phi_T(x,v) - \phi_T(x,v')  \|_\cX  \leq L_f T \text{e}^{L_f T}  \| v-v'\|_\cV
 \]
 %where $L_{\phi_T} = \exp(L_f T) \max\{1,L_f T\}$.
\end{lemma}
\begin{proof}
% The triangle inequality yields  $ \|\phi_T(x,v) - \phi_T(x',v')\| \leq \epsy^a_T + \epsy^b_T
% $, in which $\epsy^a_T =  \|  \phi_T(x,v) - \phi_T(x',v)\| $ and $\epsy^b_T = \|  \phi_T(x',v) - \phi_T(x',v')\|$. We begin by bounding the first term: by definition,
% \[
% \begin{aligned}
% \epsy^a_T
% &\leq \| x-x'\| +  \int_0^T \|  f(\phi_r(x,v),v) - f(\phi_r(x',v),v)\| \, dr
% \\
% &\leq \| x-x'\| +  L_f \int_0^T \|  \phi_r(x,v) -\phi_r(x',v)\| \, dr
% \\
% & \leq \exp(L_f T)\| x-x'\| 
% % +
% % \|  f(\phi_r(x',V),V) -  f(\phi_r(x',V'),V')\| \, dr
% % \\
% % &\leq L_f\| \|+ \int_0^T \|  f(\phi_r(x,V),V) - f(\phi_r(x',V),V)\|
% % +
% % \|  f(\phi_r(x',V),V) -  f(\phi_r(x',V'),V')\| \, dr
% \end{aligned}
% \]
% in which the last two inequalities were obtained via the Lipschitz bound in (A1) and an application of Lemma \ref{t:BellmanG}~(ii), respectively. 

By definition, and applying the triangle inequality, we obtain
\[
\begin{aligned}
 \| \phi_T(x,v) - \phi_T(x,v')  \|_\cX 
&\leq \int_0^T\|  f(\phi_r(x,v),v) -  f(\phi_r(x,v'),v')\|_\cX  \, dr
\\
&\leq L_f T \| v-v'\|_\cV +  L_f\int_0^T \|  \phi_r(x,v) - \phi_r(x,v')\|_\cX  \, dr
\\
&\leq  L_f T \text{e}^{L_f T}\| v-v'\|_\cV
\end{aligned}
\]
in which the last two inequalities were obtained via the Lipschitz bound in (A1) and an application of \Cref{t:BellmanG}~(ii), respectively. 
\end{proof}

\begin{lemma}
\label[lemma]{t:bounds_a}
Under (A1) and (A3), we have that 
\whamrm{(i)} $\displaystyle \Expect[ e^a_k \mid \cF_{k-1} ]=0$.

\whamrm{(ii)} $\displaystyle \Expect[\| e^a_k\|_\cX^2 \mid \cF_{k-1} ]\leq 4 L_f^2 T^2 \text{e}^{2 L_f T}\sigma^2_v$.

% \whamrm{(iii)} $\displaystyle \| \clE^b_k\| \leq T L_f L_\nu \| u_{k-1} - u^\star(x_{t_{k-1}}) \|$.
\end{lemma}
\begin{proof}
Part (i) follows by definition. To establish part (ii), let $v'_{k-1} \sim \cD(u_{k-1})$, sampled independently of $v_{k-1}$ given $\cF_{k-1}$. With $x_{k-1}$ and $u_{k-1}$ fixed under this conditioning, we can write
$e^a_k=\Expect_{v'_{k-1}\sim\cD(u_{k-1})}[\phi_T(x_{k-1},v_{k-1})-\phi_T(x_{k-1},v'_{k-1})]$ and
\[
\begin{aligned}
\Expect[\| e^a_k\|_\cX^2 \mid \cF_{k-1} ]
&=
\Expect[ \| \Expect_{v_{k-1}' \sim \cD(u_{k-1})} [\phi_T(x_{k-1},v_{k-1}) - \phi_T(x_{k-1},v'_{k-1})] \|^2_\cX \mid \cF_{k-1} ]
\\
&\leq 
\Expect[ \|  \phi_T(x_{k-1},v_{k-1}) - \phi_T(x_{k-1},v'_{k-1}) \|^2_\cX \mid \cF_{k-1} ] 
\\
&\leq  L_f^2 T^2 \text{e}^{2 L_f T} \Expect[\| v_{k-1}-v'_{k-1}\|_\cV^2\mid \cF_{k-1}]
\end{aligned}
\]
in which the second inequality follows from an application of Jensen's inequality, and the last bound from \Cref{t:Lip_flow}.
Let $\bar\nu_{k-1}:=\bar\nu(u_{k-1})$. Since $v_{k-1}$ and $v'_{k-1}$ have the same conditional mean $\bar\nu_{k-1}$, the last term is bounded using the centered second-moment assumption:
\[
\begin{aligned}
\Expect[\|v_{k-1}-v'_{k-1}\|_\cV^2\mid\cF_{k-1}]
&=\Expect[\|(v_{k-1}-\bar\nu_{k-1})-(v'_{k-1}-\bar\nu_{k-1})\|_\cV^2\mid\cF_{k-1}]\\
&\leq 2\Expect[\|v_{k-1}-\bar\nu_{k-1}\|_\cV^2\mid\cF_{k-1}]
+2\Expect[\|v'_{k-1}-\bar\nu_{k-1}\|_\cV^2\mid\cF_{k-1}]\\
&\leq 4\sigma_v^2.
\end{aligned}
\]

\end{proof}

\begin{lemma}
\label[lemma]{t:eb}
Under (A1), (A3), we have that 
\[
 \| e^b_k\|_\cX \leq L_f T \text{e}^{L_f T} L_\nu \| u_{k-1} -u^\star(x_{{k-1}}) \|_\cU
 \]
\end{lemma}
\begin{proof}
Fix $\gamma \sim \pi$ and observe that 
\[\begin{aligned}
 \| e^b_k\|_\cX &\leq \Expect [\| \phi_T(x_{k-1},\nu(u_{k-1},\gamma)) -\phi_T(x_{k-1},\nu(u^\star(x_{{k-1}}),\gamma))  \|_\cX]
 \\
 &\leq L_f T \text{e}^{L_f T} \Expect[\|\nu(u_{k-1},\gamma)-\nu(u^\star(x_{{k-1}}),\gamma)\|_\cV]
 \leq L_f T \text{e}^{L_f T} L_\nu \| u_{k-1} -u^\star(x_{{k-1}}) \|_\cU
 \end{aligned}
\]
in which the first inequality is obtained by applying \Cref{t:Lip_flow}. The final inequality is obtained from applications of Jensen's inequality and the  Lipschitz bound \eqref{e:Phi_Lip} assumed in (A3).
\end{proof}

\begin{lemma}
\label[lemma]{t:ec}
Under (A1), (A3), (A4), and (A5), we have that 
\[
 \| e^c_k\|_\cX \leq \frac{\sigma_f}{L_f} [\text{e}^{L_f T} (L_f T -1)+1]
 \]
\end{lemma}
\begin{proof}
By definition, we have that 
 \begin{align}
 \| e^c_k\|_\cX
 & = \Big\| \Expect_{v \sim \cD(u^\star(x_{k-1}))} \Big[\int_{0}^{T} f(\phi_s(x_{k-1},v),v) \, ds \Big] -  \int_{0}^{T}  \bar f(\xPsi(s),u^\star(x_{k-1})) \, ds \Big\|_\cX
  \nonumber
 \\
 &=\Big\| \int_{0}^{T} \Expect_{v \sim \cD(u^\star(x_{k-1}))}[ f(\phi_s(x_{k-1},v),v) -  f(\xPsi(s),v)] \, ds \Big\|_\cX
  \nonumber
  \\
  &\leq  \int_{0}^{T}  L_f \Expect_{v  \sim \cD(u^\star(x_{k-1}))} [\|\phi_s(x_{k-1},v)- \xPsi(s) \|_\cX ]\, ds
  \label{e:BG_ec}
\end{align}
where the second equality is obtained by an application of Fubini's Theorem: for each $x \in \cX$, the mapping $(s,v) \mapsto \phi_s(x,v)$ is continuous in $s$ for each $v \in \cV$ and uniformly Lipschitz continuous in $v$ for each $s \in [0,T]$ via  \Cref{t:Lip_flow}, which also implies joint measurability; moreover, the assumed Lipschitz continuity of $f$ in (A1), \Cref{t:growth_ODE}, and (A3) imply a finite second moment for $v\sim\cD(u)$ at each fixed $u$ (by the finite moment at $u=u_{\mathrm{ref}}$ and the Lipschitz bound \eqref{e:Phi_Lip}), which gives $\int^T_0\Expect_{v\sim\cD(u)}[\|f(\phi_s(x,v),v)\|_\cX] \, ds<\infty$.
The last bound is due to the Lipschitz bound in (A1).

Now, the last term in \eqref{e:BG_ec} can be written as
\[\begin{aligned}
\|\phi_s(x_{k-1},v)- \xPsi(s)  \|_\cX 
&= \Big\|
\int^s_0 f(\phi_r(x_{k-1},v),v) - \bar f(\xPsi(r),u^\star(x_{k-1})) \, dr
\Big\|_\cX
\\
& \leq 
\int^s_0 L_f \| \phi_r(x_{k-1},v)- \xPsi(r) \|_\cX \, dr + 
\int^s_0  \| f(\xPsi(r),v)- \bar f(\xPsi(r),u^\star(x_{k-1})) \|_\cX \, dr
\end{aligned}
\]
in which the last inequality was obtained by adding and subtracting $f(\xPsi(r),v)$ to the right hand side and applying the triangle inequality.

Upon taking $L_2$ norms of both sides, we obtain the upper bound
\[\begin{aligned}
\Big(\Expect_{v \sim \cD(u^\star(x_{k-1}))} \Big[\|\phi_s(x_{k-1},v)- \xPsi(s)  \|_\cX^2 \Big] \Big)^{1/2}
& \leq 
\int^s_0 L_f \Big(\Expect_{v \sim \cD(u^\star(x_{k-1}))} \Big[\|\phi_r(x_{k-1},v)- \xPsi(r)  \|_\cX^2 \Big] \Big)^{1/2} \, dr \\
& \quad + 
\int^s_0  \Big(\Expect_{v \sim \cD(u^\star(x_{k-1}))} \Big[\| f(\xPsi(r),v)- \bar f(\xPsi(r),u^\star(x_{k-1})) \|_\cX^2 \Big]  \Big)^{1/2}\, dr
\\
& \leq 
\int^s_0 L_f \Big(\Expect_{v \sim \cD(u^\star(x_{k-1}))} \Big[\|\phi_r(x_{k-1},v)- \xPsi(r)  \|_\cX^2 \Big] \Big)^{1/2} \, dr + s\sigma_f
\\
& \leq s\sigma_f  \text{e}^{L_f s}
\end{aligned}
\]
where the  inequalities follow from Minkowski’s integral inequality, the bound in (A5) and an application of \Cref{t:BellmanG}~(ii).

Substituting the above equation into \eqref{e:BG_ec} and using Jensen's inequality completes the proof:
\[
 \| e^c_k\|_\cX \leq 
 \int_{0}^{T}  L_f
 s\sigma_f  \text{e}^{L_f s} \, ds = \frac{\sigma_f}{L_f} [\text{e}^{L_f T} (L_f T -1)+1]
\]
\end{proof}

\begin{lemma}
\label[lemma]{t:ed}
Suppose that (A1), (A3) and (A4) hold. Suppose moreover that $\bar F(0) =0$. Then, we have that 
\[
 \| e^d_k\|_\cX \leq  \frac{1}{\zeta}L_{\barf}^2 L_u L_{\barF} \Big(e^{d1}_T + e^{d2}_T + e^{d3}_T + \frac{1}{L_{\barf}}e^{d4}_T\Big)\| x_{k-1} \|_\cX
 \]
 where
 \[
 \begin{aligned}
  e^{d1}_T &=\frac{1}{ L^2_{\barf}}[\text{e}^{L_{\barf}  T} (L_{\barf}T -1) +1]
 \\
  e^{d2}_T &=\frac{1}{\zeta L_{\barf}}[1 - \text{e}^{L_{\barf}  T} ]
 \\
 e^{d3}_T &=\begin{cases}
\dfrac{\text{e}^{(L_{\barf}-\zeta)T}-1}{\zeta(L_{\barf}-\zeta)},&L_{\barf}\ne\zeta,\\[1mm]
\dfrac{T}{\zeta},&L_{\barf}=\zeta.
\end{cases}
 \\
  e^{d4}_T &= \int_0^T\!(1-e^{-\zeta s})\,ds = T - \frac{1}{\zeta}[1 - \text{e}^{-\zeta T} ]
 \end{aligned}
  \]
  Moreover, the following representation holds:
  \[
e^{d1}_T+e^{d2}_T+e^{d3}_T=\int_0^T\int_0^s\!(1-e^{-\zeta r})\,dr\,e^{L_{\barf}  s}\,ds
  \]
\end{lemma}
\begin{proof}
By definition we have that 
\begin{align}
 \| e^d_k\|_\cX & = 
\Big\|\int_{0}^{T}\big[\bar f(\xPsi(s), u^\star(x_{k-1}))-\bar f(\xRS(s), u^\star(\xRS(s)))\big]\,ds\Big\|_\cX
\nonumber
\\
& \leq 
\int_{0}^{T}  \|\bar f(\xPsi(s), u^\star(x_{k-1})) - \bar f(\xRS(s), u^\star(x_{k-1}))\|_\cX \, ds
\nonumber
\\
& \quad
+\int_{0}^{T} \| \bar f(\xRS(s), u^\star(x_{k-1})) -  \bar f(\xRS(s), u^\star(\xRS(s)))\|_\cX\, ds
\nonumber
\\
& \leq \int_{0}^{T} L_{\bar f} \| \xPsi(s) -\xRS(s) \|_\cX \, ds + \int_{0}^{T} L_{\bar f} L_u \| x_{k-1} -\xRS(s) \|_\cX \, ds
\label{e:first_step}
\end{align}
where the second inequality follows from  adding and subtracting $\bar f(\xRS(s), u^\star(x_{k-1}))$ to the right hand side and applying the triangle inequality. The last bound follows from \Cref{t:Lip_conseq}~(i) along with Lipschitz continuity of $u^\star$, as given in \Cref{t:Lip_conseq}~(iii).

Now, under the assumption that $\barF(0) =0$ and the fact that $\xRS(0) = x_{k-1}$, \Cref{t:Contraction} yields the upper bound,
\begin{align}
\| x_{k-1} -\xRS(s) \|_\cX  &\leq \int^{s}_{0} \|\bar F(\psi_r(x_{k-1})) \|_\cX \, dr \leq L_{\bar F}\int^{s}_{0} \|\psi_r(x_{k-1})\|_\cX \, dr
\nonumber
\\
&
\leq L_{\bar F} \|x_{k-1} \|_\cX \int^{s}_{0} \text{e}^{-\zeta r} \, dr = \frac{L_{\bar F}}{\zeta} \|x_{k-1} \|_\cX [1-\text{e}^{-\zeta s}] 
\label{e:contract_bound}
\end{align}

The first term is bounded following similar steps as the ones employed to obtain \eqref{e:first_step}:
\[
\begin{aligned}
\| \xPsi(s) -\xRS(s) \|_\cX  &\leq \int^s_0 \| \barf(\xPsi(r), u^\star(x_{k-1})) - \barf(\xRS(r), u^\star(x_{k-1}))\|_\cX\, dr 
\\
& \quad + 
\int^s_0 \| \barf(\xRS(r), u^\star(x_{k-1})) - \barf(\xRS(r), u^\star(\xRS(r)))\|_\cX\, dr
\\
& \leq 
\int^s_0 L_{\barf}\| \xPsi(r) - \xRS(r) \|_\cX\, dr 
+ 
\int^s_0 L_{\barf} L_u\| x_{k-1} - \xRS(r) \|_\cX\, dr 
\end{aligned}
\]

Again, the last term in the above equation is bounded using the same steps employed to obtain \eqref{e:contract_bound}. Then, an application of \Cref{t:BellmanG}~(ii) gives
\[
\| \xPsi(s) -\xRS(s) \|_\cX \leq \frac{1}{\zeta} L_{\bar f} L_u L_{\bar F} \| x_{k-1} \|_\cX \Big\{s - \frac{1}{\zeta}[1 - \text{e}^{-\zeta s} ]\Big\} \text{e}^{L_{\bar f} s}
\]

Finally, plugging the above equation and \eqref{e:contract_bound} into \eqref{e:first_step} yields the final result.
\end{proof}

Let $m_k=\Expect[\|x_k\|_\cX]$ and $q_k=\Expect[\|u_k-u^\star(x_k)\|_\cU]$.
The first result that follows is a refinement of \Cref{t:growth_ODE} for the setting of this paper.

\begin{lemma}
\label[lemma]{t:better_growth_ODE}
Suppose that (A1)--(A3) hold along with (A5). If in addition $\barF(0) = 0$, the following holds:
\[
\Expect[\|  x_{k} - x_{k-1}  \|_\cX ]
\leq \{ T  \sigma_f + T(L_f +L_{\barf} L_u)   m_{k-1} + T L_{\barf} q_{k-1}  \} \text{e}^{L_f T}
\]
\end{lemma}
\begin{proof}
We begin the proof with the recognition that, by definition, $\|  x_{k} - x_{k-1}  \|_\cX = \| \int_0^T f(\phi_s(x_{k-1},v_{k-1}),v_{k-1}) \, ds\|_\cX$. Taking conditional expectations we obtain:
\begin{align}
\Expect_{v_{k-1} \sim \cD(u_{k-1})  } [\|  x_{k} - x_{k-1}  \|_\cX \mid \cF_{k-1}] 
&\leq  
\Expect_{v_{k-1} \sim \cD(u_{k-1})  } \Big[ \int_0^T \| f(\phi_s(x_{k-1},v_{k-1}),v_{k-1})\|_\cX \, ds \mid \cF_{k-1}\Big]
\nonumber
\\
& = \int_0^T \Expect_{v_{k-1} \sim \cD(u_{k-1})  } [ \| f(\phi_s(x_{k-1},v_{k-1}),v_{k-1})\|_\cX \mid \cF_{k-1}]\, ds 
\label{e:Fubini}
\end{align}

in which the first bound follows from the triangle inequality and the last equality from an application of Fubini's Theorem: for each $x \in \cX$, the mapping $(s,v) \mapsto \phi_s(x,v)$ is continuous in $s$ for each $v \in \cV$ and uniformly Lipschitz continuous in $v$ for each $s \in [0,T]$ via  \Cref{t:Lip_flow}, which also implies joint measurability; moreover, the assumed Lipschitz continuity of $f$ in (A1), \Cref{t:growth_ODE}, and (A3) imply a finite second moment for $v\sim\cD(u)$ at each fixed $u$ (by the finite moment at $u=u_{\mathrm{ref}}$ and the Lipschitz bound \eqref{e:Phi_Lip}), which gives $\int^T_0\Expect_{v\sim\cD(u)}[\|f(\phi_s(x,v),v)\|_\cX] \, ds<\infty$.

Now, under the assumed Lipschitz continuity of $f$ in (A1) we have that 
\[
\begin{aligned}
&\int_0^T \Expect_{v_{k-1} \sim \cD(u_{k-1})  } [ \| f(\phi_s(x_{k-1},v_{k-1}),v_{k-1})\|_\cX \mid \cF_{k-1}]\, ds  \\
& \leq 
\int_0^T L_f  \Expect_{v_{k-1} \sim \cD(u_{k-1})  } [ \| \phi_s(x_{k-1},v_{k-1}) \|_\cX \mid \cF_{k-1}]\, ds  
\\
& \quad + \int_0^T \Expect_{v_{k-1} \sim \cD(u_{k-1})  } [ \| f(0,v_{k-1})\|_\cX \mid \cF_{k-1}]\, ds 
\\
& \leq 
\int_0^T L_f  \Expect_{v_{k-1} \sim \cD(u_{k-1})  } [ \| \phi_s(x_{k-1},v_{k-1}) - x_{k-1} \|_\cX \mid \cF_{k-1}]\, ds 
\\
& \quad + \int_0^T [ \sigma_f +  \| \barf(0,u_{k-1})\|_\cX + L_f\|x_{k-1} \|_\cX \, ]ds 
\end{aligned}
\]
where the last inequality follows from adding and subtracting $x_{k-1}$ and $\barf(0,u_{k-1})$ in the first term and second terms, respectively, followed by applications of the triangle inequality and the bound in (A5). 

Substituting the above equation into \eqref{e:Fubini}, taking expectations of both sides and applying \Cref{t:BellmanG}~(ii) we obtain 
\[
\Expect [\|  x_{k} - x_{k-1}  \|_\cX ]
\leq  \{ \sigma_f + \Expect [ \| \barf(0,u_{k-1})\|_\cX  ]+ L_f  \Expect [\|x_{k-1} \|_\cX] \} 
T \text{e}^{L_f T}
\]

Finally, the proof is complete upon bounding $\| \barf(0,u_{k-1})\|_\cX$, via \Cref{t:Lip_conseq}~(i), (iii) and the fact that $\barF(0) = \barf(0,u^\star(0))=0$:
\[
\begin{aligned}
\| \barf(0,u_{k-1})\|_\cX 
&\leq \| \barf(0,u_{k-1}) -\barf(0,u^\star(x_{k-1}))  \|_\cX  + \| \barf(0,u^\star(x_{k-1}))  - \barf(0,u^\star(0))  \|_\cX 
\\
&\leq 
L_{\barf} \| u_{k-1} - u^\star(x_{k-1}) \|_\cU + L_{\barf} L_u \| x_{k-1}\|_\cX
\end{aligned}
\]

\end{proof}

\begin{lemma}
\label[lemma]{t:m_rec}
Suppose that (A1)--(A5) hold. Suppose moreover that $\bar F(0) =0$. Then, the following holds:
\[
m_k \leq \Big[\text{e}^{-\zeta T} + \frac{1}{\zeta}L_{\bar f}^2 L_u L_{\bar F} \Big(e^{d1}_T + e^{d2}_T + e^{d3}_T + \frac{1}{L_{\bar f}}e^{d4}_T\Big) \Big] m_{k-1} +    L_f T \text{e}^{L_f T} L_\nu q_{k-1} 
+   w_m(n,T)
 \]
 where 
 \[
 w_m(n,T) =2 L_f T \text{e}^{L_f T} \sigma_v  + \frac{\sigma_f}{L_f} [\text{e}^{L_f T} (L_f T -1)+1] \, .
 \]
\end{lemma}
\begin{proof}
The proof begins by writing $x_k = \psi_T(x_{k-1}) + e^a_k +e^b_k +e^c_k +e^d_k  $. Upon taking conditional expectations and using the triangle inequality, we obtain:
\[
\begin{aligned}
\Expect[  \| x_k\|_\cX \mid \cF_{k-1} ] 
&\leq \Expect[\| \psi_T(x_{k-1}) \|_\cX  + \| e^a_k\|_\cX  +\| e^b_k\|_\cX   +\| e^c_k\|_\cX  + \| e^d_k\|_\cX  \mid \cF_{k-1}] 
\\
&\leq 
\Big[\text{e}^{-\zeta T} + \frac{1}{\zeta}L_{\barf}^2 L_u L_{\barF} \Big(e^{d1}_T + e^{d2}_T + e^{d3}_T + \frac{1}{L_{\barf}}e^{d4}_T\Big) \Big] \| x_{k-1}\|_{\cX}
\\
& \quad 
+ L_f T \text{e}^{L_f T} L_\nu \| u_{k-1} - u^\star(x_{k-1})\|_\cU
+2 L_f T \text{e}^{L_f T}\sigma_v +\frac{\sigma_f}{L_f} [\text{e}^{L_f T} (L_f T -1)+1]
\end{aligned}
\]
in which the last inequality follows from applications of \Cref{t:Contraction}~(ii), \Cref{t:bounds_a}, \Cref{t:eb}, \Cref{t:ec},
\Cref{t:ed}. The proof is complete upon taking expectations of both sides of the above equation.
\end{proof}

\begin{lemma}
\label[lemma]{t:q_rec}
Suppose that (A1)--(A3) hold along with (A5). If in addition $\barF(0)=0$, then, for every $n\geq1$,
\begin{align}
q_k
&\leq
\rho^n\bigl(1+TL_uL_{\barf}\text{e}^{L_fT}\bigr)q_{k-1}
+\rho^nL_uT(L_f+L_{\barf}L_u)\text{e}^{L_fT}m_{k-1}
+w_q(n,T),
\label{eq:q_rec_stochastic}
\end{align}
where
\begin{equation}\label{eq:wq_stochastic}
w_q(n,T):=\rho^nL_uT\sigma_f\text{e}^{L_fT}
+\frac{1-\rho^n}{1-\rho}\sigma_G.
\end{equation}
\end{lemma}
\begin{proof}
At time $kT$, the algorithm initializes with $u_{k-1,0}=u_{k-1}$ and reuses the physical response $w_{k-1,0}=v_{k-1}$. All $n$ updates are evaluated at the newly sampled state $x_k$.
Using the fixed-point identity $u^\star(x_k)=\sfG(x_k,u^\star(x_k))$, write
\[
u_{k-1,j+1}-u^\star(x_k)
=\sfG(x_k,u_{k-1,j})-\sfG(x_k,u^\star(x_k))
+\Delta(x_k,u_{k-1,j},w_{k-1,j}).
\]
Taking norms and conditional expectations, the contraction bound in \eqref{eq:A2_contraction}, conditional Jensen's inequality, and \eqref{eq:A2_oracle} give
\[
\begin{aligned}
\Expect[\|u_{k-1,j+1}-u^\star(x_k)\|_\cU\mid\cH_{k-1,j}]
&\leq\rho\Expect[\|u_{k-1,j}-u^\star(x_k)\|_\cU\mid\cH_{k-1,j}]+\sigma_G.
\end{aligned}
\]
%In particular, for $j=0$ the conditional expectation on the right must be retained: $x_k$ depends on $v_{k-1}$ and need not be $\cH_{k-1,0}$-measurable. 
Taking unconditional expectations and iterating over $j=0,\ldots,n-1$ yields
\begin{equation}\label{eq:inner_first_moment_n}
q_k\leq\rho^n\Expect[\|u_{k-1}-u^\star(x_k)\|_\cU]
+\frac{1-\rho^n}{1-\rho}\sigma_G.
\end{equation}
%No independence between the physical response and the oracle error is used.

By the triangle inequality and \Cref{t:Lip_conseq}~(iii),
\[
\Expect[\|u_{k-1}-u^\star(x_k)\|_\cU]
\leq q_{k-1}+L_u\Expect[\|x_k-x_{k-1}\|_\cX].
\]
Combining this inequality with \eqref{eq:inner_first_moment_n} and \Cref{t:better_growth_ODE} gives
\[
\begin{aligned}
q_k\leq{}&\rho^nq_{k-1}
+\rho^nL_uT\text{e}^{L_fT}
\bigl[\sigma_f+(L_f+L_{\barf}L_u)m_{k-1}+L_{\barf}q_{k-1}\bigr]
+\frac{1-\rho^n}{1-\rho}\sigma_G,
\end{aligned}
\]
which proves the claim, including $\rho=0$.
\end{proof}

\begin{proof}
[Proof of \Cref{t:recur_total}.] The proof follows directly from \Cref{t:m_rec} and \Cref{t:q_rec}.
\end{proof}

% Suppose that (A1)--(A5) hold. Suppose moreover that $\barF(0) =0$. Then, the following holds for the joint process $(m_k,q_k)^\transpose$:
% \begin{equation}
% \begin{bmatrix}
% m_k
% \\
% q_k
% \end{bmatrix} 
% \leq \cA(n,T)\begin{bmatrix}
% m_{k-1}
% \\
% q_{k-1}
% \end{bmatrix} +
% \begin{bmatrix}
% w_m(n,T)
% \\
% w_q(n,T)
% \end{bmatrix}
% \label{e:moment_recur}
% \end{equation}
% in which $\cA(n,T) \eqdef 
% \begin{bmatrix}
% \cA_{11} & \cA_{12} 
% \\
% \cA_{21} & \cA_{22}
% \end{bmatrix}$ with
% \[
% \begin{aligned}
% \cA_{11} &= \text{e}^{-\zeta T} + \frac{1}{\zeta}L_{\barf}^2 L_u L_{\barF} \Big(e^{d1}_T + e^{d2}_T + e^{d3}_T + \frac{1}{L_{\barf}}e^{d4}_T\Big) \, , \qquad 
% \cA_{22} = \rho^{n} 
% \\
% \cA_{12} &= L_f T \text{e}^{L_f T} L_\nu \, , \qquad \qquad
% \qquad \qquad \qquad
% \cA_{21} =\rho^{n} L_u L_f  T \text{e}^{L_f T}
% \end{aligned}
% \]
% with $w_m(n,T),w_q(n,T)$  as defined by \Cref{t:m_rec} and \Cref{t:q_rec}.
% \qed
% \end{corollary}

\begin{proof}[Proof of \Cref{t:Moment_ball}.]
Iterating \eqref{e:moment_recur}, we have that
\[
\begin{bmatrix}
m_k
\\
q_k
\end{bmatrix} 
\leq (\cA(n,T))^k \begin{bmatrix}
m_{0}
\\
q_{0}
\end{bmatrix} + \sum_{i=0}^{k-1} (\cA(n,T))^i
\begin{bmatrix}
w_m(n,T)
\\
w_q(n,T)
\end{bmatrix}
\]
By the hypothesis of \Cref{t:Moment_ball}, $\cA(n,T)$ is Schur. Thus, $\lim_{k \to \infty} (\cA(n,T))^k = 0$ and $\lim_{k \to \infty} \sum_{i=0}^{k-1} (\cA(n,T))^i = (I-\cA(n,T))^{-1}$. In view of that, the proof is complete upon taking the limit supremum of both sides of the above equation and computing the inverse of $I-\cA(n,T)$,
\[
(I-\cA(n,T))^{-1} = \frac{1}{\det(I - \cA(n,T))}
\begin{bmatrix}
1 - \cA_{22} & \cA_{12}
\\
\cA_{21} & 1 - \cA_{11}
\end{bmatrix}
\]
which leads to 
\[
\begin{bmatrix}
\overline{m}
\\
\overline{q}
\end{bmatrix} \eqdef 
\frac{1}{(1 - \cA_{11}) (1 - \cA_{22}) - \cA_{12} \cA_{21}}
\begin{bmatrix}
(1 - \cA_{22}) w_m(n,T) + \cA_{12} w_q(n,T)
\\
\cA_{21} w_m(n,T) + (1 - \cA_{11}) w_q(n,T)
\end{bmatrix}
\] 
\end{proof}

\begin{proof}
[Proof of \Cref{t:all_time_first_moment}.]
Write $z_k:=(m_k,q_k)^\transpose$, $w:=(w_m(n,T),w_q(n,T))^\transpose$, and $\overline z:=(\overline m,\overline q)^\transpose$. Since $\cA(n,T)$ is nonnegative and Schur, we obtain the following, after iterating the recursion inequality \eqref{e:moment_recur},
\begin{equation}
z_k\leq \cA(n,T)^kz_0+\sum_{j=0}^{k-1}\cA(n,T)^jw
\leq \cA(n,T)^kz_0+\overline z,
\label{eq:all_time_sampled_bound}
\end{equation}
where the sum is zero for $k=0$ and $\overline z=\sum_{j=0}^{\infty}\cA(n,T)^jw\geq0$.

For $0\leq\tau<T$, write $a_\tau:=\tau e^{L_f\tau}$ and 
\[
b_\tau:=\begin{bmatrix}1+L_u+a_\tau (L_f+L_{\bar f}L_u)\\1+a_\tau L_{\bar f}\end{bmatrix},
\]
and observe that $b_\tau\leq b_T$.

An application of \Cref{t:better_growth_ODE} over the interval $[kT,kT+\tau]$ yields the upper bound
\begin{equation}
\Expect[\|x(kT+\tau)-x_k\|_\cX]
\leq a_\tau\bigl[\sigma_f+(L_f+L_{\bar f}L_u) m_k+L_{\bar f}q_k\bigr].
\label{eq:all_time_intersample_growth}
\end{equation}

%Indeed, conditioning on $\cF_k$ before the draw of $v_k$, (A1) and (A5) bound the expected speed by $L_f$ times the expected displacement from $x_k$, plus
% $\sigma_f+L_f\|x_k\|_\cX+\|\bar f(0,u_k)\|_\cX$.
% Using $\bar f(0,u^\star(0))=0$ and \Cref{t:Lip_conseq}, the last norm is bounded by
% $L_{\bar f}\|u_k-u^\star(x_k)\|_\cU+L_{\bar f}L_u\|x_k\|_\cX$.
% Integration, Gronwall's inequality, and total expectation give \eqref{eq:all_time_intersample_growth}.

Moreover, since $u(kT+\tau)=u_k$, the triangle inequality and the assumed Lipschitz continuity of $u^\star$ give
\[
\Expect[\|u(kT+\tau)-u^\star(0)\|_\cU]
\leq 
\Expect[\|u_k-u^\star(x_k)\|_\cU] + \Expect[\|u^\star(x_k)-u^\star(0)\|_\cU] 
\leq q_k+L_u m_k.
\]

Therefore, we obtain the following bound by using the two bounds above along with the definition of $\cE$ and substituting into \eqref{eq:all_time_sampled_bound},
\begin{align}
\mathcal E(kT+\tau)
&\leq b_\tau^\transpose z_k+a_\tau\sigma_f\nonumber\\
&\leq b_T^\transpose \cA(n,T)^kz_0+b_T^\transpose\overline z+a_T\sigma_f
=b_T^\transpose \cA(n,T)^kz_0+R(n,T).
\label{eq:all_time_comparison}
\end{align}

Now, choose any $\theta\in \real$ such that $\rho(\cA(n,T) )< \theta<1$. Schur stability of $\cA(n,T)$ implies that there is an $M\geq1$ such that $\|\cA(n,T)^k\|_1\leq M\theta^k$ for every $k\geq0$, where $\|\cdot\|_1$ is the induced matrix $1$-norm. The triangle inequality and the Lipschitz property of $u^\star$  in \Cref{t:Lip_conseq}~(iii) also give
\[
\|z_0\|_1=m_0+q_0\leq(1+L_u)\mathcal E(0).
\]
Setting $\lambda:=-\log(\theta)/T>0$ and
$C:=(1+L_u)M\|b_T\|_\infty/\theta\geq1$, we have $\theta^k\leq\theta^{-1}e^{-\lambda t}$ for $k=\lfloor t/T\rfloor$, so that 
\[
b_T^\transpose\cA(n,T)^kz_0
\leq\|b_T\|_\infty\|\cA(n,T)^k\|_1\|z_0\|_1
\leq Ce^{-\lambda t}\mathcal E(0);
\]
hence \eqref{eq:all_time_comparison} proves \eqref{eq:all_time_first_moment}, including the sampling instants with the stated right-continuous convention for $u(t)$. The limit-superior bound follows by letting $t\to\infty$. Finally, \Cref{t:recur_total} gives $w\to0$ as the noise levels vanish, so $\overline z\to0$ and $R(n,T)\to0$ with $n$ and $T$ fixed. In the zero-noise case the same formulas give $R(n,T)=0$.
\end{proof}

\subsection{Ultimate Boundedness of First Moment}

%The following definitions and lemmas will be of use to the remaining proofs. 

%Recall $C_1$, $C_2$, $a$, and $K$ from \eqref{eq:schur_constants}, and define
The following definitions and lemmas will be of use to the remaining proofs. Let 
\begin{align}C_1&:=L_\barf L_u L_{\barF} = L_{\barf}^2 L_u(1+L_\nu L_u)\, , \qquad 
C_2:=\max\{4L_f+2\zeta, 2 L_\barf\}
\nonumber
\\
d_T &:=\frac{1}{\zeta} L_{\barf}^2L_uL_{\barF}
\left(e^{d1}_T+e^{d2}_T+e^{d3}_T+\frac{1}{L_{\barf}} e^{d4}_T \right)
\nonumber
\\
h(T,\xi)&:=\int_0^T e^{\xi(T-s)}\,ds=\tfrac{e^{\xi T}-1}{\xi}\ (\xi\neq0),\quad h(T,0)=T
\label{e:h_def}
\end{align}

The function $h$ is nonnegative, zero if and only if $T=0$, strictly increasing in $T$, and strictly increasing in $\xi$ whenever $T>0$, and
satisfies $h(T,\xi)\ge T$ for $\xi\ge0$.

\begin{lemma}
\label[lemma]{t:flow}
The following bounds hold for all $T>0$,
\whamrm{(i)} $\displaystyle  \dfrac{\bigl(Te^{L_fT}\bigr)^2}{1-e^{-\zeta T}}\le\dfrac1\zeta\,h(T,C_2)$

 \whamrm{(ii)} If in addition $c\ge0$, $\ Te^{cT}\le h(T,2c)$.
\end{lemma}
\begin{proof}
We begin by establishing part (ii). Integrating the right hand side, the statement becomes $0 \leq e^{2cT} -1 -2 cT e^{cT} = \gamma(cT)$. If $c=0$, it follows that $e^{2cT} -1 -2 cT e^{cT} =0$. If on the other hand $cT>0$, $\gamma(cT) \geq 0$ since $\gamma'(cT)  = 2e^{cT}(e^{cT} -1 -cT) \geq 0$ along with the fact that $ 1+a\leq e^a$ for any $a\in \real$.

Now, we turn to part (i).
Again using the bound $ 1+a\leq e^a$,  we obtain $\zeta Te^{-\zeta T} \leq 1-e^{-\zeta T}$, yielding the following:
\[
\frac{\bigl(Te^{L_fT}\bigr)^2}{1-e^{-\zeta T}}
\le\frac{T^2e^{2L_fT}}{\zeta Te^{-\zeta T}}=\frac{T}{\zeta}\,e^{(2L_f+\zeta)T}
\le\frac1\zeta\,h\bigl(T,4 L_f+2\zeta \bigr)\le\frac1\zeta\,h(T,C_2),
\] in which the last two inequalities are obtained from part (ii) and the fact that $h\bigl(T,4 L_f+2\zeta ) \leq h\bigl(T,C_2) $ since $h$ is strictly increasing in both of its arguments and $4 L_f+2\zeta \leq C_2$.
\end{proof}

\begin{lemma}
\label[lemma]{t:holdenv}
The following upper bound holds for all $T>0$,
\[
%\frac{1}{\zeta}L_{\barf}^2 L_u L_{\barF} \Big(e^{d1}_T + e^{d2}_T + e^{d3}_T + \frac{1}{L_{\barf}}e^{d4}_T\Big)
d_T \le\dfrac{1-e^{-\zeta T}}{\zeta}\,h(T,C_2)\,C_1
\]
\end{lemma}
\begin{proof}
The definition of $C_1$ means that the desired result is equivalent to the following upper bound:
\[
e^{d4}_T+ L_{\barf} \bigl(e^{d1}_T+e^{d2}_T+e^{d3}_T\bigr)\le(1-e^{-\zeta T})h(T,C_2)
\]

We begin with the first term. Since $s \leq T$, it follows that $\int_0^T\!(1-e^{-\zeta s})\,ds \leq (1-e^{-\zeta T}) \int_0^T 1 \,ds  =  (1-e^{-\zeta T})T$.

Applying similar steps as the ones above, we have that 
\[
 L_{\barf} \bigl(e^{d1}_T+e^{d2}_T+e^{d3}_T\bigr)  = L_{\barf} 
 \int_0^T\int_0^s\!(1-e^{-\zeta r})\,dr\,e^{L_{\barf}  s}\,ds
 \leq   L_{\barf} (1-e^{-\zeta T})
 \int^T_0 s e^{L_{\barf}  s}\,ds \leq L_{\barf} (1-e^{-\zeta T}) e^{d1}_T
\]

Recalling the fact that $h$ is strictly increasing in both of its arguments, it follows that $h(T,2 L_{\barf}) \leq h(T,C_2)$. Thus, adding the two terms above, dividing both sides by $(1-e^{-\zeta T})$ and multiplying by $L_{\barf}$, it suffices to establish 
\[
\epsilon(L_{\barf} T) :=
L_{\barf} h(T,2 L_{\barf})  - L_{\barf} T - L_{\barf}^2  e^{d1}_T =  \frac{1}{2} [e^{2 L_{\barf} T} -1 ] -L_{\barf} T - [e^{L_{\barf} T}(L_{\barf} T-1)+1]  \ge 0
\]
By definition, $\epsilon(L_{\barf} T)$ is convex on $L_{\barf} T \in [0,\infty)$ with $\epsilon(0) = \epsilon'(0) = 0$ and $\epsilon''(a)\geq0$ for $a\geq0$, yielding $\epsilon \geq 0$.

% Adding the two branches, the claim follows once
% $T(1-e^{-\zeta T})+\tfrac{\zeta C_2}{2}T^2h(T,C_2)\le(1-e^{-\zeta T})h(T,C_2)$; dividing by
% $T(1-e^{-\zeta T})>0$ this is
% \begin{equation}\label{e:reduced}
% 1+\frac{\zeta C_2}{2}\cdot\frac{T^2}{1-e^{-\zeta T}}\ \le\ \frac{h(T,C_2)}{T}=\frac{e^{C_2 T}-1}{C_2 T}.
% \end{equation}
\end{proof}

\begin{lemma}
    \label[lemma]{t:2by2_matrix} Define the matrix 
    \[
    M:=\begin{bmatrix}
            a & b \\ c & d
        \end{bmatrix}
    \]
        where $a,b,c,d\geq 0$. Then, $\rho\left(M\right) <1$ if and only if the following two conditions hold:
    \begin{equation*}
        (1-a)(1-d)> bc\, , \qquad a+d < 2 \, .
    \end{equation*}
\end{lemma}
% \vspace{.2cm}
% \begin{proof}
%     The eigenvalues of the matrix $M$ are 
% \begin{align*}
%         \lambda_{1} = \frac{a + d -\sqrt{(a-d)^2 + 4bc }}{2},\\
%         \lambda_{2} = \frac{a + d +\sqrt{(a-d)^2 + 4bc }}{2},
% \end{align*}
% and they both are  real. Since $|\lambda_1|\leq \lambda_2$,
%     we conclude that $\rho(M)<1$ if and only if $\lambda_2=\left(a + d +\sqrt{(a-d)^2 + 4bc }\right)/2<1 $. Then, we have the following: 
%     \begin{align*}
%         & \hspace{-1.4cm} \left(a + d +\sqrt{(a-d)^2 + 4bc }\right)/2<1 \\\Leftrightarrow ~~ & 2-a-d > \sqrt{(a-d)^2 + 4bc} \\
%         \Leftrightarrow ~~ & (2-a-d)^2 > (a-d)^2 + 4bc,~2-a-d> 0 \\
%         \Leftrightarrow ~~ & 4ad - 4(a+d) + 4 > 4bc,~2-a-d> 0 \\
%         \Leftrightarrow ~~ & (1-a)(1-d) > bc,~2-a-d> 0.
%     \end{align*}
% This concludes the proof. 
% \end{proof}

\begin{proof}[Proof of \Cref{t:A_small_T}.]
Fix $n\geq1$.
The integral representation in \Cref{t:ed} gives $d_T=O(T^2)$ as $T\downarrow0$. Consequently, the entries of the matrix in \Cref{t:recur_total} admit the upper bounds:
\[
\cA_{11}=1-\zeta T+O(T^2),\quad
\cA_{12}=O(T),\quad\cA_{21}=O(T),\quad
\cA_{22}=\rho^n+O(T)\, , 
\]
which in turn yield
\[
\begin{aligned}
\det(I-\cA) &= (1-\cA_{11}) (1-\cA_{22}) - \cA_{21} \cA_{12}
=\zeta(1-\rho^n)T+O(T^2)>0
\\
\cA_{11}+\cA_{22} &= 1+\rho^n + O(T) <2
\end{aligned}
\]
for all sufficiently small $T>0$. The above conditions satisfy the hypotheses of \Cref{t:2by2_matrix}, so $\cA(n,T)$ is Schur.
\end{proof}

\begin{proof}[Proof of \Cref{t:A_is_schur}.]
If $L_u=0$, 
%the coefficient of $\|x_{k-1}\|_\cX$ in the bound on 
it follows that $\|e^d_k\|_\cX =0$, $\cA_{21}=0$, and the diagonal entries of $\cA(n,T)$ are $\text{e}^{-\zeta T}$ and $\rho^n$. Thus $\cA(n,T)$ is Schur for every $T>0$, which proves the branch $T(n)=+\infty$.

Now suppose that $L_u>0$ and $\overline p_n<1$. We leverage \Cref{t:2by2_matrix} to prove the desired result in this setting. We begin by establishing that $\cA_{22}<1$ for any $0<T <T(n)$ under the assumptions of the theorem. Since $h$ is strictly increasing in its first variable, we have
\[
h(T,C_2) < h(T(n),C_2) = \frac{\zeta}{C_1 + D(n)} \leq \frac{\zeta}{C_1}
\]
where the last bound is due to $D(n)\geq 0$. Now, from \Cref{t:flow}~(ii) and the fact that $2 L_f \leq C_2$, we have that $T \text{e}^{L_f T} \leq h(T,2 L_f) \leq h(T,  C_2) \leq \zeta /C_1$. This implies that $\cA_{22}$ can be upper bounded as follows
\[
\cA_{22} = \rho^{n} (1+L_\barf L_u  T \text{e}^{L_f T} ) \leq \rho^{n} (1+L_\barf L_u  \zeta/C_1 ) = \overline{p}_n < 1
\]
in which the last bound follows from assumption. The second inequality follows from the definition of $C_1$, giving $L_\barf L_u  \zeta/C_1 = \zeta/L_{\barF}$.

We now inspect the following condition: $(1-\cA_{11}) (1-\cA_{22}) > \cA_{21} \cA_{12}$. Dividing both sides by $(1-\text{e}^{-\zeta T})(1-\cA_{22})$, we obtain the equivalent condition:
\begin{equation}
\frac{d_T}{(1-\text{e}^{-\zeta T})} + \frac{\cA_{12} \cA_{21}}{(1-\text{e}^{-\zeta T}) (1-\cA_{22})} <1
\label{e:schur_bound}
\end{equation}
Using the definitions of $\cA_{12}$ and $\cA_{21}$, it follows that $\cA_{12} \cA_{21} = \rho^{n} L_u L_f  L_\nu(L_f + L_\barf L_u) [T \text{e}^{L_f T}]^2 $. In view of that, we  apply \Cref{t:holdenv} and \Cref{t:flow}~(i) to bound the first and second terms of the left hand side of \eqref{e:schur_bound}, respectively, which leads to
\[
\frac{d_T}{(1-\text{e}^{-\zeta T})} + \frac{\cA_{12} \cA_{21}}{(1-\text{e}^{-\zeta T}) (1-\cA_{22})}  
\leq 
\frac{1}{\zeta} h(T,C_2) [C_1 + D(n)]
\]

Hence, the first condition holds if  $h(T,C_2)< \zeta/[C_1 + D(n)]$, which follows from \eqref{e:h_def} for any $0<T<T(n)$
with 
\[
T(n)=\frac{1}{C_2}\,\log\!\left(1+\frac{\zeta\,C_2}{\,C_1+D(n)\,}\right)
\]

Moreover, if $h(T,C_2)< \zeta/[C_1 + D(n)]$, it also follows that $\frac{1}{\zeta} h(T,C_2) C_1 <1$, giving $d_T< 1 - \text{e}^{-\zeta T}$, via \Cref{t:holdenv}.
This also implies that $\cA_{11}<1$, which renders $\cA_{11} + \cA_{22}<2$ since $\cA_{22}<1$ as previously established.
\end{proof}

\subsection{Coupling with the Reduced Model}

\begin{proof}[Proof of \Cref{t:Incr_stab}.]
The reverse triangle inequality gives
\[
\left|\Expect[\|x_k-\xRM(kT)\|_\cX]-m_k\right|
\leq\|\xRM(kT)\|_\cX
\leq 
\text{e}^{-\zeta kT}\|\xRM(0)\|
\]
in which the last bound follows from \Cref{t:Contraction}~(ii). 

The right hand side of the above inequality vanishes as $k \to \infty$ due to the assumption that the RM is contractive in (A4).
Thus, the sequences $\Expect[\|x_k-\xRM(kT)\|_\cX]$ and $\{ m_k\}$ have the same limit superior, and \Cref{t:Moment_ball} yields
\[
\limsup_{k\to\infty}\Expect[\|x_k-\xRM(kT)\|_\cX]
=\limsup_{k\to\infty}m_k\leq\overline m.
\]
%No equality between $x_0$ and $\xRM_0$ is required.
\end{proof}

\subsection{Extensions to Second Moment}

Throughout this section, we write $\langle a,b\rangle_\cX:=a^\transpose Pb$ for the inner product inducing $\|\cdot\|_\cX$, so that $\|x\|_\cX^2=\langle x,x\rangle_\cX$.

We begin this Section with a second moment version of \Cref{t:better_growth_ODE}.

\begin{lemma}
\label[lemma]{t:better_growth_ODE_2}
Suppose that (A1)--(A3) hold along with (A5). If in addition $\barF(0) = 0$, the following holds:
\[
\Expect[\|  x_{k} - x_{k-1}  \|^2_\cX ]
\leq 3 \{ T^2  \sigma^2_f +  T^2 (L_f +L_{\barf} L_u)^2   m^{(2)}_{k-1} + T^2 L^2_{\barf} q^{(2)}_{k-1}  \} \text{e}^{2 L_f T}
\]
\end{lemma}
\begin{proof}
Similarly to the proof of \Cref{t:better_growth_ODE}, we begin with the recognition that, by definition, $\|  x_{k} - x_{k-1}  \|_\cX = \| \int_0^T f(\phi_s(x_{k-1},v_{k-1}),v_{k-1}) \, ds\|_\cX$. Taking conditional $L_2$ norms we obtain:
\begin{align}
\Big(\Expect_{v_{k-1} \sim \cD(u_{k-1})  } [\|  x_{k} - x_{k-1}  \|^2_\cX \mid \cF_{k-1}]\Big)^{1/2} 
&=  
\Big(\Expect_{v_{k-1} \sim \cD(u_{k-1})  } \Big[  \Big\| \int_0^T f(\phi_s(x_{k-1},v_{k-1}),v_{k-1})  \, ds \Big\|^2_\cX \mid \cF_{k-1}\Big]
\Big)^{1/2}
\nonumber
\\
& \leq \int_0^T \Big( \Expect_{v_{k-1} \sim \cD(u_{k-1})  } [ \| f(\phi_s(x_{k-1},v_{k-1}),v_{k-1})\|^2_\cX \mid \cF_{k-1}] \Big)^{1/2} \, ds 
\label{e:Mink}
\end{align}
in which the inequality follows
from Minkowski’s integral inequality.

% : for each $x \in \cX$, the mapping $(s,v) \mapsto \phi_s(x,v)$ is continuous in $s$ $v \in \cV$ and uniformly Lipschitz continuous in $v$ for each $s \in [0,T]$ via  \Cref{t:Lip_flow}, which also implies joint measurability; moreover, the assumed Lipschitz continuity of $f$ in (A1), \Cref{t:growth_ODE}, and (A3) imply a finite second moment for $v\sim\cD(u)$ at each fixed $u$ (by the finite moment at \blue{$u=u_{\mathrm{ref}}$} and the same-seed Lipschitz bound), which gives $\int^T_0\Expect_{v\sim\cD(u)}[\|f(\phi_s(x,v),v)\|_\cX] \, ds<\infty$.

Now, under the assumed Lipschitz continuity of $f$ in (A1) we have that 
\[
\begin{aligned}
&\int_0^T \Big(\Expect_{v_{k-1} \sim \cD(u_{k-1})  } [ \| f(\phi_s(x_{k-1},v_{k-1}),v_{k-1})\|^2_\cX \mid \cF_{k-1}]  \Big)^{1/2} \, ds 
\\
& \leq 
\int_0^T L_f \Big( \Expect_{v_{k-1} \sim \cD(u_{k-1})  } [ \| \phi_s(x_{k-1},v_{k-1}) \|^2_\cX \mid \cF_{k-1}] \Big)^{1/2}\, ds  
\\
& \quad + \int_0^T  \Big(\Expect_{v_{k-1} \sim \cD(u_{k-1})  } [ \| f(0,v_{k-1})\|^2_\cX \mid \cF_{k-1}] \Big)^{1/2}\, ds 
\\
& \leq 
\int_0^T L_f\Big(\Expect_{v_{k-1} \sim \cD(u_{k-1})  } [ \| \phi_s(x_{k-1},v_{k-1}) - x_{k-1} \|^2_\cX \mid \cF_{k-1}] \Big)^{1/2}\, ds 
\\
& \quad + \int_0^T [ \sigma_f +  \| \barf(0,u_{k-1})\|_\cX + L_f\|x_{k-1} \|_\cX \, ]ds 
\end{aligned}
\]
where the last inequality follows from adding and subtracting $x_{k-1}$ and $\barf(0,u_{k-1})$ in the first term and second terms, respectively, followed by applications of the triangle inequality and the bound in (A5). 

Substituting the above equation into \eqref{e:Mink} and applying \Cref{t:BellmanG}~(ii) we obtain 
\[
\Big(\Expect_{v_{k-1} \sim \cD(u_{k-1})  } [\|  x_{k} - x_{k-1}  \|^2_\cX \mid \cF_{k-1}]\Big)^{1/2} 
\leq [ \sigma_f + \| \barf(0,u_{k-1})\|_\cX  + L_f \|x_{k-1} \|_\cX  ] 
T \text{e}^{L_f T}
\]

The second term can be bounded via \Cref{t:Lip_conseq}~(i), (iii) and the fact that $\barF(0) = \barf(0,u^\star(0))=0$:
\[
\begin{aligned}
\| \barf(0,u_{k-1})\|_\cX 
&\leq \| \barf(0,u_{k-1}) -\barf(0,u^\star(x_{k-1}))  \|_\cX  + \| \barf(0,u^\star(x_{k-1}))  - \barf(0,u^\star(0))  \|_\cX 
\\
&\leq 
L_{\barf} \| u_{k-1} - u^\star(x_{k-1}) \|_\cU + L_{\barf} L_u \| x_{k-1}\|_\cX
\end{aligned}
\]

Squaring both sides, applying the identity $\Big(\sum_{i=1}^n a_i\Big)^2 \leq n \sum_{i=1}^n a_i^2, a_i \in \real$ and taking expectations completes the proof.

\end{proof}

\begin{lemma}
\label[lemma]{t:m2_rec}
Suppose that (A1)--(A5) hold, $\bar F(0)=0$, and $\|x\|_\cX=\sqrt{x^\transpose Px}$ for some $P\succ0$, with (A4) satisfied in this same norm. Then, the following holds:
\[
m^{(2)}_k 
\leq \Big\{\text{e}^{-\zeta T} + \frac{3}{1-\text{e}^{-\zeta T}}\Big[\frac{1}{\zeta}L_{\bar f}^2 L_u L_{\bar F} \Big(e^{d1}_T + e^{d2}_T + e^{d3}_T + \frac{1}{L_{\bar f}}e^{d4}_T\Big)\Big]^2 \Big\} m_{k-1}^{(2)} +   \frac{3}{1-\text{e}^{-\zeta T}} L^2_f T^2 \text{e}^{2 L_f T} L^2_\nu q_{k-1}^{(2)}
+   w_m^{(2)}(n,T)
 \]
 where 
 \[
 w_m^{(2)}(n,T) =4 L_f^2 T^2 \text{e}^{2 L_f T}\sigma^2_v  + \frac{3}{1-\text{e}^{-\zeta T}}\frac{\sigma^2_f}{L^2_f} [\text{e}^{L_f T} (L_f T -1)+1]^2
 \]
\end{lemma}
\begin{proof}
Similarly to the proof of \Cref{t:m_rec}, we begin by writing $x_k = \psi_T(x_{k-1}) + e^a_k +e^b_k +e^c_k +e^d_k  $ and defining $h_k \eqdef \psi_T(x_{k-1}) +e^b_k +e^c_k +e^d_k $. Upon taking squared norms and conditional expectations, we obtain:
\begin{align}
\Expect[  \| x_k\|^2_\cX \mid \cF_{k-1} ] 
&= \Expect[\|  h_k  \|^2_\cX  \mid \cF_{k-1}]
+
2 \Expect[ \langle h_k,e^a_k\rangle_\cX  \mid \cF_{k-1}]
+
\Expect[\|  e^a_k  \|^2_\cX  \mid \cF_{k-1}]
\nonumber
\\
&\leq 
\|  h_k  \|^2_\cX 
+
4 L_f^2 T^2 \text{e}^{2 L_f T}\sigma^2_v
\label{e:step_1_m2_rec}
\end{align}
in which the last inequality follows from the fact that $h_k$ is $\cF_{k-1}$-measurable, the identity $\Expect[ e^a_k  \mid \cF_{k-1}] =0$ in part (i) of  \Cref{t:bounds_a}, and the second moment bound in \Cref{t:bounds_a}~(ii).

Now, it remains to bound the first term. Again, expanding the square we have
\[
\begin{aligned}
\|  h_k  \|^2_\cX  &= \| \psi_T(x_{k-1}) \|_\cX^2 + 2  \langle\psi_T(x_{k-1}),e^b_k+e^c_k+e^d_k\rangle_\cX
+ \| e^b_k +e^c_k +e^d_k\|_\cX^2
\\
& \leq 
\| \psi_T(x_{k-1}) \|_\cX^2 + 2  \| \psi_T(x_{k-1})\|_\cX \|e^b_k +e^c_k +e^d_k\|_\cX
+ \| e^b_k +e^c_k +e^d_k\|_\cX^2
\\
& \leq (1+\varepsilon)\| \psi_T(x_{k-1}) \|_\cX^2
+
(1+\varepsilon^{-1})\| e^b_k +e^c_k +e^d_k\|_\cX^2
\end{aligned}
\]
where the first inequality is due to the Cauchy-Schwarz inequality and the last bound due to the Peter-Paul inequality. We choose $\varepsilon = \text{e}^{\zeta T} -1$ in the above equation and apply the identity $\Big(\sum_{i=1}^n a_i\Big)^2 \leq n \sum_{i=1}^n a_i^2, a_i \in \real$ to obtain:
\[
\begin{aligned}
\|  h_k  \|^2_\cX &\leq \text{e}^{\zeta T}\| \psi_T(x_{k-1}) \|_\cX^2
+
\frac{3}{1-\text{e}^{-\zeta T}}[\| e^b_k \|_\cX^2 + \|e^c_k\|_\cX^2 + \|e^d_k\|_\cX^2]
\\
& \leq 
\Big\{\text{e}^{-\zeta T} + \frac{3}{1-\text{e}^{-\zeta T}}\Big[\frac{1}{\zeta}L_{\bar f}^2 L_u L_{\bar F} \Big(e^{d1}_T + e^{d2}_T + e^{d3}_T + \frac{1}{L_{\bar f}}e^{d4}_T\Big)\Big]^2 \Big\} \|x_{k-1} \|_\cX^2
\\
&\quad 
+ 
 \frac{3}{1-\text{e}^{-\zeta T}} L^2_f T^2 \text{e}^{2 L_f T} L^2_\nu \|u_{k-1}  - u^\star(x_{k-1})\|_\cU^2 + \frac{3}{1-\text{e}^{-\zeta T}}\frac{\sigma^2_f}{L^2_f} [\text{e}^{L_f T} (L_f T -1)+1]^2
\end{aligned}
\]
where, again, the last bound follows from similar steps as the ones in the proof of \Cref{t:m_rec}: the right hand side of the first inequality is bounded through applications \Cref{t:Contraction}~(ii), \Cref{t:eb}, \Cref{t:ec},
\Cref{t:ed}. The proof is complete upon substituting the above equation into \eqref{e:step_1_m2_rec} and later taking expectations of both sides.
\end{proof}

\begin{lemma}
\label[lemma]{t:q2_rec}
Suppose that (A1)--(A3) hold along with (A5). If in addition $\barF(0)=0$, then, for every $n\geq1$,
\begin{align}
q^{(2)}_k
&\leq\rho^n\left(1+\frac{3\rho^{n/2}}{1-\rho^{n/2}}
T^2L_u^2L_{\barf}^2\text{e}^{2L_fT}\right)q^{(2)}_{k-1}
+\frac{3\rho^{3n/2}}{1-\rho^{n/2}}
L_u^2T^2(L_f+L_{\barf}L_u)^2\text{e}^{2L_fT}m^{(2)}_{k-1}
+w_q^{(2)}(n,T),
\label{eq:q_rec_stochastic_2}
\end{align}
where
\begin{equation}\label{eq:wq_stochastic_2}
w_q^{(2)}(n,T):=
\frac{3\rho^{3n/2}}{1-\rho^{n/2}}L_u^2T^2\sigma_f^2\text{e}^{2L_fT}
+\frac{1-\rho^{3n/2}}{(1-\rho^{1/2})(1-\rho^{3/2})}\sigma_G^2.
\end{equation}
%The decision norm $\|\cdot\|_\cU$ may be any norm.
\end{lemma}
\begin{proof}
We follow the same steps as the ones employed in the proof of \Cref{t:q_rec} to obtain
\begin{equation}
u_{k-1,j+1}-u^\star(x_k)
=\sfG(x_k,u_{k-1,j})-\sfG(x_k,u^\star(x_k))
+\Delta(x_k,u_{k-1,j},w_{k-1,j}),
\label{e:u_err_2}
\end{equation}

Now, suppose $0<\rho<1$. For any norm, any two vectors $a,b \in \real^m$, and any $\varepsilon>0$, the triangle inequality and the Peter-Paul inequality imply
\[
\|a+b\|^2\leq(1+\varepsilon)\|a\|^2
+(1+\varepsilon^{-1})\|b\|^2.
\]

Applying the above inequality to \eqref{e:u_err_2} with $\varepsilon=\rho^{-1/2}-1$, taking conditional expectations, and using the contraction and moment bounds in (A2) gives
\[
\begin{aligned}
\Expect[\|u_{k-1,j+1}-u^\star(x_k)\|_\cU^2\mid\cH_{k-1,j}]
&\leq\rho^{3/2}\Expect[\|u_{k-1,j}-u^\star(x_k)\|_\cU^2\mid\cH_{k-1,j}]
+\frac{\sigma_G^2}{1-\rho^{1/2}}.
\end{aligned}
\]
The conditional expectations above are retained also for $j=0$, when $x_k$ depends on the first sample. Taking unconditional expectations and iterating yields
\begin{equation}\label{eq:inner_second_moment_n}
q_k^{(2)}\leq\rho^{3n/2}\Expect[\|u_{k-1}-u^\star(x_k)\|_\cU^2]
+\frac{1-\rho^{3n/2}}{(1-\rho^{1/2})(1-\rho^{3/2})}\sigma_G^2.
\end{equation}
Next, we apply the above inequality with $\varepsilon'=\rho^{-n/2}-1$ after adding and subtracting $u^\star(x_{k-1})$ inside the norm of the first term on the right-hand side of \eqref{eq:inner_second_moment_n}. By \Cref{t:Lip_conseq}~(iii),
\[
\Expect[\|u_{k-1}-u^\star(x_k)\|_\cU^2]
\leq\rho^{-n/2}q_{k-1}^{(2)}
+\frac{L_u^2}{1-\rho^{n/2}}\Expect[\|x_k-x_{k-1}\|_\cX^2].
\]
Combining the above inequality with \eqref{eq:inner_second_moment_n} and \Cref{t:better_growth_ODE_2} gives
\[
\begin{aligned}
q_k^{(2)}\leq{}&\rho^nq_{k-1}^{(2)}
+\frac{3\rho^{3n/2}}{1-\rho^{n/2}}L_u^2T^2\text{e}^{2L_fT}
\left[\sigma_f^2+(L_f+L_{\barf}L_u)^2m_{k-1}^{(2)}+L_{\barf}^2q_{k-1}^{(2)}\right]
+\frac{1-\rho^{3n/2}}{(1-\rho^{1/2})(1-\rho^{3/2})}\sigma_G^2,
\end{aligned}
\]
which is the asserted bound. 
%No conditional unbiasedness or independence of the stochastic perturbation of the mean map  $\Delta$ is used.
If $\rho=0$, the mean map is independent of its decision argument and equals $u^\star(x)$. The error after the final update is therefore $\Delta(x_k,u_{k-1,n-1},w_{k-1,n-1})$, so (A2) gives $q_k^{(2)}\leq\sigma_G^2$ directly. This is precisely \eqref{eq:q_rec_stochastic_2} at $\rho=0$.
\end{proof}

\begin{proof}
[Proof of \Cref{t:recur_total_2}.] The proof follows directly from \Cref{t:m2_rec} and \Cref{t:q2_rec}.
\end{proof}

\begin{proof}[Proof of \Cref{t:Moment_ball_2}.]
By the hypothesis of \Cref{t:Moment_ball_2}, $\cA^{(2)}(n,T)$ is Schur. Iterating the second-moment recursion in \eqref{e:moment_recur_2} and taking its limit supremum, exactly as in the proof of \Cref{t:Moment_ball}, gives the desired result with
\[
\begin{bmatrix}
\overline{m}^{(2)}
\\
\overline{q}^{(2)}
\end{bmatrix} \eqdef 
\frac{1}{(1 - \cA^{(2)}_{11}) (1 - \cA^{(2)}_{22}) - \cA^{(2)}_{12} \cA^{(2)}_{21}}
\begin{bmatrix}
(1 - \cA^{(2)}_{22}) w^{(2)}_m(n,T) + \cA^{(2)}_{12} w^{(2)}_q(n,T)
\\
\cA^{(2)}_{21} w^{(2)}_m(n,T) + (1 - \cA^{(2)}_{11}) w^{(2)}_q(n,T)
\end{bmatrix}
\] 
\end{proof}

\begin{proof}[Proof of \Cref{t:A_small_T_2}.]
Fix $n\geq1$. The integral representation in \Cref{t:ed} gives $d_T=O(T^2)$ as $T\downarrow0$. 

Analogously as in the proof of \Cref{t:A_small_T}, the entries of $\cA^{(2)}$ in \Cref{t:recur_total_2} admit the upper bounds:
\[
\cA_{11}^{(2)}=1-\zeta T+O(T^2),\quad
\cA_{12}^{(2)}=O(T),\quad\cA_{21}^{(2)}=O(T^2),\quad
\cA_{22}^{(2)}=\rho^n+O(T^2).
\]
These estimates also hold at $\rho=0$, when the lower row is zero. Hence
\[
\begin{aligned}
\det(I-\cA^{(2)})&=(1-\cA_{11}^{(2)})(1-\cA_{22}^{(2)}) - \cA_{21}^{(2)}\cA_{12}^{(2)} = \zeta(1-\rho^n)T+O(T^2)>0,
\\
\cA_{11}^{(2)}+\cA_{22}^{(2)} &= 1+ \rho^n + O(T)<2 
\end{aligned}
\]
for all sufficiently small $T>0$. A second application of \Cref{t:2by2_matrix} 
completes the proof.
%proves the asserted small-$T$ existence for every fixed $n$, without either restriction $\overline p_n<1$ or $\overline p_n^{(2)}<1$.
\end{proof}

\begin{proof}[Proof of \Cref{t:A_is_schur_2}.]
If $L_u=0$, the matrix $\cA^{(2)}(n,T)$ is upper triangular with diagonal entries $\text{e}^{-\zeta T}$ and $\rho^n$. It is Schur for every $T>0$, proving the branch $T^{(2)}(n)=+\infty$.

Suppose $L_u>0$ and $\overline p_n^{(2)}<1$.
% , and write 
% \[
% d_T = \frac{1}{\zeta}L_{\bar f}^2 L_u L_{\bar F} \Big(e^{d1}_T + e^{d2}_T + e^{d3}_T + \frac{1}{L_{\bar f}}e^{d4}_T\Big)
% \]
% in which $e^{d1}_T,\cdots,e^{d4}_T $ are given in \Cref{t:ed}.
We first establish that $\cA^{(2)}_{22}<1$ for any $0<T <T^{(2)}(n)$ under the assumptions of the theorem. Since $h$ is strictly increasing in its first variable, we have
\[
h(T,C_2)<\frac{\zeta}{\sqrt{3C_1^2+D^{(2)}(n)}}
\leq\frac{\zeta}{\sqrt{3}C_1}.
\]
where the last bound is due to $D^{(2)}(n)\geq 0$. Now, again from \Cref{t:flow}~(ii) and the fact that $2 L_f \leq C_2$, we have that $T \text{e}^{L_f T} \leq h(T,2 L_f) \leq h(T,  C_2) \leq \zeta /(\sqrt{3}C_1)$. Similarly, we have $T^2 \text{e}^{2L_f T}\leq \zeta^2 /(3 C^2_1)$.

This implies that $\cA^{(2)}_{22}$ admits the upper bound
\[
\begin{aligned}
\cA_{22}^{(2)}
&=\rho^n\left(1+\frac{3\rho^{n/2}}{1-\rho^{n/2}}
T^2L_u^2L_{\barf}^2\text{e}^{2L_fT}\right)\\
&\leq\rho^n\left(1+\frac{\zeta^2\rho^{n/2}}{(1-\rho^{n/2})L_{\barF}^2}\right)
=\overline p_n^{(2)}<1,
\end{aligned}
\]
where $L_{\barf}^2L_u^2\zeta^2/C_1^2=\zeta^2/L_{\barF}^2$.

We now inspect the determinant condition: $(1-\cA^{(2)}_{11}) (1-\cA^{(2)}_{22}) > \cA^{(2)}_{21} \cA^{(2)}_{12}$. Dividing both sides by $(1-\text{e}^{-\zeta T})(1-\cA^{(2)}_{22})$, we obtain the equivalent condition:
\begin{equation}\label{e:schur_bound_2}
\frac{3d_T^2}{(1-\text{e}^{-\zeta T})^2}
+\frac{\cA_{12}^{(2)}\cA_{21}^{(2)}}
{(1-\text{e}^{-\zeta T})(1-\cA_{22}^{(2)})}<1.
\end{equation}
The off-diagonal product is
\[
\cA_{12}^{(2)}\cA_{21}^{(2)}
=\frac{9\rho^{3n/2}L_u^2L_f^2L_\nu^2(L_f+L_{\barf}L_u)^2}
{(1-\text{e}^{-\zeta T})(1-\rho^{n/2})}
\bigl(T\text{e}^{L_fT}\bigr)^4.
\]
Using \Cref{t:holdenv} and \Cref{t:flow}~(i), and $1-\cA_{22}^{(2)}\geq1-\overline p_n^{(2)}$ gives
\[
\frac{3d_T^2}{(1-\text{e}^{-\zeta T})^2}
+\frac{\cA_{12}^{(2)}\cA_{21}^{(2)}}
{(1-\text{e}^{-\zeta T})(1-\cA_{22}^{(2)})}
\leq\frac{h(T,C_2)^2}{\zeta^2}\bigl(3C_1^2+D^{(2)}(n)\bigr)<1.
\]
In particular, $3d_T^2<(1-\text{e}^{-\zeta T})^2$, so
$\cA_{11}^{(2)}=\text{e}^{-\zeta T}+3d_T^2/(1-\text{e}^{-\zeta T})<1$.
Thus $\cA_{11}^{(2)}+\cA_{22}^{(2)}<2$, and \Cref{t:2by2_matrix} proves the claim.
\end{proof}

\begin{proof}[Proof of \Cref{t:Incr_stab_2}.]
The proof follows similarly to the proof of \Cref{t:Incr_stab}. Again, the assumed contractivity of the RM in (A4)
gives $\|\xRM(kT)\|_\cX\leq\text{e}^{-\zeta kT}\|\xRM(0)\|_\cX\to0$ as $k \to \infty$.
The triangle and reverse triangle inequalities imply
\[
\left|\|x_k-\xRM(kT)\|_\cX^2-\|x_k\|_\cX^2\right|
\leq2\|\xRM(kT)\|_\cX\|x_k\|_\cX+\|\xRM(kT)\|_\cX^2.
\]
Now, upon taking expectations of both sides of the above identity, we bound the first term in the right-hand side via the Cauchy--Schwarz inequality:
\[
\left|\Expect[\|x_k-\xRM(kT)\|_\cX^2]-m_k^{(2)}\right|
\leq2\|\xRM(kT)\|_\cX\sqrt{m_k^{(2)}}+\|\xRM(kT)\|_\cX^2\longrightarrow0\, ,
\]
in which the right-hand side goes to zero as $k \to \infty$ since \Cref{t:Moment_ball_2} bounds the limit supremum of $m_k^{(2)}$. Therefore,
\[
\limsup_{k\to\infty}\Expect[\|x_k-\xRM(kT)\|_\cX^2]
=\limsup_{k\to\infty}m_k^{(2)}\leq\overline m^{(2)}.
\]
%No equality between the two initial states is required.
\end{proof}

%\clearpage

\bibliographystyle{IEEEtran}
\bibliography{biblio_v8}

\clearpage

\end{document}